\documentclass[10pt,reqno]{amsart}
\usepackage[T1]{fontenc}
\usepackage{lmodern,amsmath,amssymb,amsthm,mathtools,booktabs,xcolor,tikz}
\usetikzlibrary{arrows.meta}
\usepackage[a4paper,left=25mm,right=25mm,top=24mm,bottom=24mm]{geometry}

\definecolor{ink}{HTML}{1B3B5F}
\definecolor{accent}{HTML}{8C3B2B}
\definecolor{muted}{HTML}{50606C}
\definecolor{tint}{HTML}{EEF3F7}

\usepackage[colorlinks,linkcolor=ink,citecolor=ink,urlcolor=ink,bookmarksnumbered=true]{hyperref}
\hypersetup{
  pdftitle={Almost Positive Sectional Curvature with a Two-Dimensional Exceptional Set},
  pdfsubject={Sharp Hausdorff dimension threshold, conformal removability, and a real-analytic metric on L(5,2) x S3}
}

\allowdisplaybreaks[1]

\newcommand{\R}{\mathbb{R}}
\newcommand{\C}{\mathbb{C}}
\newcommand{\Z}{\mathbb{Z}}

\newcommand{\SO}{\mathrm{SO}}
\newcommand{\pr}{\operatorname{pr}}
\newcommand{\grad}{\operatorname{grad}}
\newcommand{\Hess}{\operatorname{Hess}}

\newcommand{\diag}{\operatorname{diag}}
\newcommand{\tr}{\operatorname{tr}}
\newcommand{\Rea}{\operatorname{Re}}

\newcommand{\Span}{\operatorname{span}}
\newcommand{\dist}{\operatorname{dist}}
\newcommand{\ip}[2]{\langle #1,#2\rangle}
\newcommand{\abs}[1]{\lvert #1\rvert}
\newcommand{\norm}[1]{\lVert #1\rVert}
\newcommand{\A}{\mathcal{A}}
\newcommand{\D}{\mathcal{D}}
\newcommand{\F}{\mathcal{F}}
\newcommand{\HH}{\mathcal{H}}
\newcommand{\Q}{\mathcal{Q}}
\newcommand{\Pp}{\mathcal{P}}
\newcommand{\RR}{\mathcal{R}}
\newcommand{\JJ}{\mathcal{J}}
\newcommand{\II}{\mathrm{II}}
\newcommand{\Sph}{S^3}
\newcommand{\cM}{\widetilde{M}}
\newcommand{\xx}{\mathbf{X}}
\newcommand{\yy}{\mathbf{Y}}
\newcommand{\diff}{\mathrm{d}}
\newcommand{\Grass}{\mathrm{Gr}_2}
\newcommand{\dd}{\,\mathrm{d}}

\theoremstyle{plain}
\newtheorem{theorem}{Theorem}

\newtheorem{prop}{Proposition}[section]
\newtheorem{lemma}[prop]{Lemma}
\newtheorem*{corollary}{Corollary}

\theoremstyle{remark}
\newtheorem{remark}[prop]{Remark}

\numberwithin{equation}{section}

\title[Almost positive curvature with a two-dimensional exceptional set]{Almost Positive Sectional Curvature with a Two-Dimensional Exceptional Set}
 \author{Yuhang Liu$^{*1}$}
 \author{Qingyun Qian$^2$}
 \email{yuhang.liu02@xjtlu.edu.cn}
\date{14 December 2026}

\begin{document}
 \footnotetext[1]{Department of Applied Mathematics, Xi'an Jiaotong-Liverpool University}
\footnotetext[2]{Thrust of Advanced Materials and Quantum Science and Technology Center, The Hong Kong University of Science and Technology (Guangzhou)}
\begin{abstract}
How small can the set of points carrying a zero-curvature two-plane be on a closed manifold that admits no metric of positive sectional curvature? Among nonnegatively curved metrics on closed manifolds of dimension at least four, we prove that the least possible Hausdorff dimension of this exceptional set is two, and that the same sharp threshold persists even if one requires only that a $C^2$ neighborhood of the metric contain no positively curved metric. The lower bound follows from a conformal deformation: whenever the exceptional locus has zero two-dimensional Hausdorff measure, an arbitrarily small smooth conformal change makes all sectional curvatures strictly positive. For sharpness, we construct a real-analytic metric of nonnegative sectional curvature on the six-manifold $L(5,2)\times S^3$---where Synge's theorem rules out everywhere positive curvature---whose flat two-planes are precisely the tangent planes of three embedded, totally geodesic, flat two-tori. The construction starts from a diagonal Cheeger submersion on $S^3\times S^3$, eliminates the orthogonal family of flat tori by a volume-form perturbation, and uses two $\Z/5\Z$-equivariant quadratic maps together with a globally analytic second-order correction to make all remaining directions strictly positively curved. As a geometric consequence, we also determine the exact length and location of all minimizing closed geodesics in the four nontrivial free homotopy classes of $L(5,2)\times S^3$.
\end{abstract}

\maketitle

\section{Introduction}
\label{sec:intro}

For a closed Riemannian manifold $(M,g)$ of nonnegative sectional curvature, let
\[
  Z(g) := \bigl\{x \in M : \sec_g(\sigma) = 0 \text{ for some } \sigma \in \Grass(T_x M)\bigr\}
\]
denote the compact set of points carrying at least one zero-curvature tangent two-plane. The metric $g$ is \emph{almost positively curved} if $Z(g)$ has empty interior, and \emph{quasipositively curved} if $Z(g) \neq M$. We ask how small $Z(g)$ can be when $M$ admits no metric of everywhere positive sectional curvature.

\begin{theorem}[Conformal removability]\label{thm:removal}
Let $(M, g)$ be a closed Riemannian manifold with $\dim M \ge 2$ and $\sec_g \ge 0$. If $\HH^2(Z(g)) = 0$, then there exists a smooth function $u$ on $M$ such that $e^{-2tu}g$ has strictly positive sectional curvature for every sufficiently small $t > 0$.
\end{theorem}

Here and below, $\HH^2$ is normalized to agree with ordinary surface area on smooth surfaces. To attain the resulting dimension-two threshold with finite positive area, identify $\Sph$ with the unit sphere in $\C^2 \cong \R^4$, set $\zeta := e^{2\pi i/5}$, and define
\begin{equation}\label{eq:cover}
  A(z, w) := (\zeta z, \zeta^2 w), \qquad
  \cM := \Sph \times \Sph, \qquad
  M := \cM / \Gamma, \qquad
  \Gamma := \langle(A, A)\rangle \cong \Z/5\Z.
\end{equation}
We use the convention $L(5, 2) := \Sph / \langle A \rangle$ for the three-dimensional lens space.

\begin{theorem}[Attainment on $L(5,2)\times S^3$]\label{thm:main}
The closed, connected, orientable six-manifold $M$ of~\eqref{eq:cover} is real-analytically diffeomorphic to $L(5,2)\times \Sph$ and admits no smooth Riemannian metric of everywhere positive sectional curvature. It carries a real-analytic Riemannian metric $g$ with $\sec_g \ge 0$ whose zero-curvature two-planes are precisely the tangent planes of three embedded, totally geodesic, flat two-tori $\bar T_z, \bar T_w, \bar T_\R \subset M$, where $\bar T_z$ and $\bar T_w$ are disjoint and $\bar T_\R$ meets each of them cleanly and $g$-orthogonally in four points. In particular, $Z(g) = \bar T_z \cup \bar T_w \cup \bar T_\R$ satisfies
\[
  0 < \HH^2(Z(g)) < \infty, \qquad
  \dim_{\mathrm H} Z(g) = 2, \qquad
  \sec_g > 0 \quad \text{on } M \setminus Z(g).
\]
\end{theorem}

\begin{corollary}
Among closed connected Riemannian manifolds $(M^n, g)$ with $n \ge 4$ admitting no metric of everywhere positive sectional curvature, the smallest possible Hausdorff dimension of a subset $E \subset M$ outside which $\sec_g > 0$ (and in particular of $Z(g)$ when $\sec_g \ge 0$) is two:
\[
  \min_{(M^n, g)} \dim_{\mathrm H} Z(g) = 2.
\]
\end{corollary}

\begin{proof}
Because $n \ge 4$, any subset $E \subset M$ with $\dim_{\mathrm H} E \le 2$ has empty interior, so strict positivity of $\sec_g$ on $M \setminus E$ forces $\sec_g \ge 0$ everywhere by continuity and implies $Z(g) \subset E$. If $\dim_{\mathrm H} E < 2$, then $\HH^2(Z(g)) = 0$ and Theorem~\ref{thm:removal} produces positively curved metrics converging to $g$ in $C^\infty$. Conversely, Theorem~\ref{thm:main} attains $\dim_{\mathrm H} Z(g) = 2$ in both settings.
\end{proof}


\begin{remark}
In Theorem~\ref{thm:main}, the exceptional locus $Z(g)$ is singular at the eight pairwise intersection points, even though each individual torus is embedded and their three Gauss images in $\Grass(TM)$ are disjoint. It remains open whether the same obstruction can be realized with $Z(g)$ a single smoothly embedded surface, or on a four-dimensional manifold.
\end{remark}

\textbf{AI declaration:} Various LLMs including ChatGPT 5.6 sol pro, 6 astra, 6.2 astra, 6.3 astra, Claude Fable 5.2 max, Gemini Neon are used in mathematical exploration and language refinement. The authors have manually checked the correctness of mathematical arguments and polished the manuscript. 

\textbf{Acknowledgement:} We thank Professor Xiaohua Zhu, Professor Wolfgang Ziller and Professor Jian Ge for helpful discussions on this problem. We also thank Zipei Nie, Minbo Gao, Hu Tan and Yao Xiao for using their AI models to carry out preliminary search and obtain partial results. The first author also thanks his family members, in particular his wife, mother-in-law, mother and his 1-year-old son and daughter, for supporting his academic work.

\subsection{Relation to previous work}

The topological obstruction is essential for the lower bound in the corollary: on spheres $S^m$ ($m \ge 3$), Y.~Liu~\cite{Liu} recently constructed smooth nonnegatively curved metrics whose nonempty zero-point locus $Z(g)$ has Hausdorff dimension $1/2$.

By Wilking's seminal construction~\cite{Wi}---notably on $P_\R T\R P^3 \cong \R P^3 \times \R P^2$, where Synge's theorem forbids everywhere positive curvature---and subsequent homogeneous-bundle and biquotient constructions~\cite{Ta,Ke,De}, almost positivity is strictly weaker than everywhere positive sectional curvature. On finite quotients of Wallach spaces obstructed by Synge's theorem, Gao and Liu~\cite{GL} constructed almost positively curved metrics in dimensions $12$ and $24$ whose zero-point loci have Hausdorff dimensions $11$ and $23$, respectively. In previously analyzed obstructed examples, $Z(g)$ thus has codimension one (or nonempty interior in quasipositive examples). Theorem~\ref{thm:main} achieves codimension four and absolute Hausdorff dimension two, while Theorem~\ref{thm:removal} explains why absolute dimension two is the universal threshold.

Our perturbative construction builds on the second-variation flattening-perturbation viewpoint of Brendle and Hung~\cite{BH} and the diagonal submersion framework on $\Sph \times \Sph$ of Guo, Fang, and Lu~\cite{GFL} (in particular minimizing over the full Grassmann bundle, separating the two flat-torus families by a first perturbation, and controlling degenerate directions). While guided by these ideas, all arguments below are completely self-contained. A crucial structural difference arises from the free cyclic quotient $(A, A)$: in~\cite{GFL}, a linear height function on $\R^4$ singles out one distinguished torus inside Family~I, after which a second linear perturbation removes even that torus (as $\Sph \times \Sph$ carries no Synge obstruction). On our quotient $M = \cM/\Gamma$, however, $A(z, w) = (\zeta z, \zeta^2 w)$ fixes no nonzero vector in $\R^4$, so no nonzero $A$-invariant linear height exists. Passing to the lowest nontrivial equivariant degree forces us to replace linear heights by a pair of $A$-equivariant quadratic maps $\Q_1, \Q_2$. Their normal projections vanish simultaneously on precisely seven invariant tori upstairs (projecting to $\bar T_z, \bar T_w, \bar T_\R$ downstairs), producing both quadratic degeneracies at $L_0, \dots, L_4$ and mixed quartic degeneracies at $P_z, P_w$. These new features are handled respectively by an exact fixed-torus tilt-translation identity, a globally analytic gluing across $\{p = \pm q\}$ via a quadratic trace identity, and a weighted fourth-order Taylor estimate near the coordinate tori.

\subsection{Geometry of the three exceptional tori}

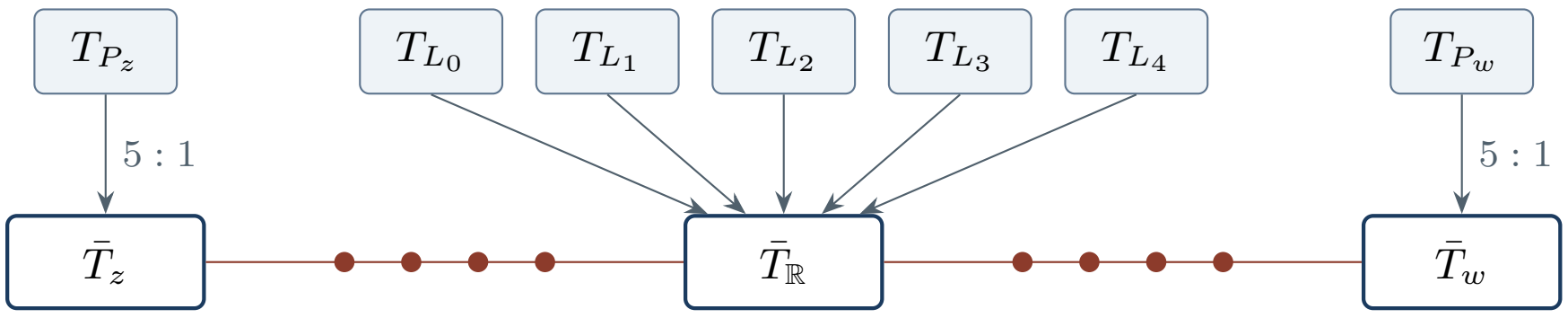
\begin{figure}[ht]
\centering
\begin{tikzpicture}[x=1cm,y=1cm,>=Stealth,
  up/.style={font=\small,draw=ink!70,fill=tint,rounded corners=2pt,minimum width=1.05cm,minimum height=.62cm},
  down/.style={font=\small,draw=ink,thick,rounded corners=2pt,minimum width=1.45cm,minimum height=.68cm}]
  \node[up] (Z) at (0,1.55) {$T_{P_z}$};
  \node[up] (W) at (10,1.55) {$T_{P_w}$};
  \foreach \k in {0,1,2,3,4}{
    \node[up] (U\k) at ({2.4+1.3*\k},1.55) {$T_{L_{\k}}$};
  }
  \node[down] (z) at (0,0) {$\bar T_z$};
  \node[down] (w) at (10,0) {$\bar T_w$};
  \node[down] (real) at (5,0) {$\bar T_{\R}$};
  \draw[->,muted] (Z) -- node[right,font=\footnotesize] {$5:1$} (z);
  \draw[->,muted] (W) -- node[right,font=\footnotesize] {$5:1$} (w);
  \foreach \k in {0,1,2,3,4}{
    \draw[->,muted] (U\k.south) -- ([xshift={(\k-2)*.28cm}]real.north);
  }
  \foreach \i/\j in {z/real,real/w}{
    \draw[accent] (\i.east) -- (\j.west);
    \foreach \t in {0.29,0.43,0.57,0.71}{
      \path (\i.east) -- (\j.west) node[pos=\t,fill=accent,circle,inner sep=1.5pt] {};
    }
  }
\end{tikzpicture}
\caption{The quotient map $\cM \to M$ on the seven invariant tori upstairs. Each middle arrow is a diffeomorphism onto $\bar T_\R$, and the four dots on each segment mark the four orthogonal intersection points with $\bar T_z$ and $\bar T_w$.}
\label{fig:orbits}
\end{figure}

For each real two-plane $L \in \Grass(\R^4)$, write $C_L := L \cap \Sph$ and $T_L := C_L \times C_L \subset \cM$. Upstairs on $\cM$, our metric retains zero curvature precisely on the tangent planes of seven such tori: the two complex coordinate planes $P_z := \C \times \{0\}$, $P_w := \{0\} \times \C$, and the five real planes
\begin{equation}\label{eq:seven}
  L_k := \{(\zeta^k t_1, \zeta^{2k} t_2) : t_1, t_2 \in \R\}, \qquad k = 0, 1, 2, 3, 4.
\end{equation}
The map $A$ preserves $P_z$ and $P_w$---rotating each circle by $2\pi/5$ or $4\pi/5$---and cyclically permutes $L_0, \dots, L_4$ via $A(L_k) = L_{k+1 \bmod 5}$. Thus $T_{P_z}$ and $T_{P_w}$ cover embedded tori $\bar T_z, \bar T_w \subset M$ with degree $5$, while the five pairwise disjoint tori $T_{L_k}$ project diffeomorphically onto a single embedded torus $\bar T_\R \subset M$ (Figure~\ref{fig:orbits}). Since $L_0 = \R \times \R$ meets $P_z$ in $\R \times \{0\}$ and $P_w$ in $\{0\} \times \R$, $T_{L_0}$ intersects $T_{P_z}$ at $(\pm 1,0)\times(\pm 1,0)$ and $T_{P_w}$ at $(0,\pm 1)\times(0,\pm 1)$, yielding four intersection points in each pair downstairs. Because two distinct two-planes remain flat at every intersection point, excess zero planes cannot be controlled purely pointwise; one must minimize sectional curvature along fibers in the Grassmann bundle $\Grass(T\cM)$.

\subsection{Proof strategy and outline}

Section~\ref{sec:lower} proves Theorem~\ref{thm:removal}, constructs the explicit real-analytic diffeomorphism $M \cong L(5,2)\times\Sph$, and records Synge's obstruction. Starting in Section~\ref{sec:background}, we work upstairs on $\cM$ with the two-parameter real-analytic family
\begin{equation}\label{eq:ansatz}
  g_{\delta,s} := g_0 + \delta H + s h + s^2 k.
\end{equation}
Each term serves a distinct geometric purpose, summarized in Table~\ref{tab:strategy}. Section~\ref{sec:background} develops the transverse reduction lemma, analyzes the diagonal Cheeger submersion $g_0$, and eliminates Family~II via $\delta H$. Section~\ref{sec:coords} sets up the regular cylinder coordinates and normal geometry of Family~I. Section~\ref{sec:mean} builds the basic perturbation $h_\Q$ and evaluates its strictly positive radial mean directly on the fixed torus via the tilt-translation identity of Lemma~\ref{lem:shift}. Section~\ref{sec:maps} introduces $\Q_1, \Q_2$, decouples $h = h_{\Q_+} + \iota^* h_{\Q_-}$, and classifies the seven zeros and degeneracy orders of $\rho$. Section~\ref{sec:redistribution} averages out the radial oscillation by gluing the globally analytic correction $k$ across $\{p = \pm q\}$ via Lemma~\ref{lem:trace_id}. Section~\ref{sec:uniform} proves the uniform relative bound near all seven exceptional tori and completes the proof of Theorem~\ref{thm:main}. Finally, Section~\ref{sec:geodesics} identifies all minimizing closed geodesics in the nontrivial free homotopy classes (Proposition~\ref{prop:shortest}).

\begin{table}[ht]
\centering
\small
\begin{tabular}{@{}llllc@{}}
\toprule
Step & Tensor & Geometric role & Remaining zero planes & Sec. \\
\midrule
Background & $g_0$ & Diagonal Cheeger submersion on $\cM$ & $\D_{\mathrm I} \sqcup \D_{\mathrm{II}}$ & \S\ref{sec:background} \\
1st step & $\delta H$ & Volume-form twist breaking Family~II & $\D_{\mathrm I}$ & \S\ref{sec:background} \\
2nd step & $s h$ & Equivariant $\Q_\pm$; positive radial mean & $\D_{\mathrm I}$ (mean $>0$ off 7 tori) & \S\ref{sec:coords}--\S\ref{sec:maps} \\
Averaging & $s^2 k$ & Intrinsic redistribution across $\{p=\pm q\}$ & 7 tori ($O(s^2)$ level) & \S\ref{sec:redistribution} \\
Closure & $g_{\delta,s}$ & Reflection + weighted Taylor; quotient by $\Gamma$ & $\bar T_z, \bar T_w, \bar T_\R$ & \S\ref{sec:uniform} \\
\bottomrule
\end{tabular}
\caption{Architecture of the perturbative construction of $g_{\delta,s}$ in~\eqref{eq:ansatz}.}
\label{tab:strategy}
\end{table}

\section{Conformal Removability and the Topology of \texorpdfstring{$M$}{M}}
\label{sec:lower}

\subsection{Proof of Theorem~\ref{thm:removal}}

The logarithmic cutoff below exploits the dimensional threshold directly: on any two-plane $\sigma$, $\tr_\sigma g = 2$ while $\abs{\pr_\sigma\grad r}^2 \le 1$, so a bump of radius $\varepsilon$ gains a uniform positive amount inside $B(p,\varepsilon)$ at global cost $O(\varepsilon^2)$.

\begin{proof}[Proof of Theorem~\ref{thm:removal}]
If $Z(g) = \emptyset$, take $u \equiv 0$. Assume $Z(g) \neq \emptyset$, and fix $R_0 > 0$ strictly below the injectivity radius of $(M, g)$ so that geodesic normal coordinates of radius $R_0$ satisfy uniform derivative bounds independent of center. Choose a smooth cutoff $\chi : [0,\infty) \to [0,1]$ equal to $1$ on $[0, R_0/2]$ and vanishing on $[3R_0/4, \infty)$. For $p \in M$ and $0 < \varepsilon < R_0/4$, set $r := d_g(p, \cdot)$ and extend
\[
  U_{p,\varepsilon} := \frac{1}{2}\varepsilon^2 \chi(r)\log(r^2 + \varepsilon^2)
\]
by zero outside $B(p, R_0)$. Since $r^2$ is smooth on $B(p, R_0)$ and $r^2 + \varepsilon^2 > 0$, $U_{p,\varepsilon} \in C^\infty(M)$.

In normal coordinates centered at $p$, the Christoffel symbols are $O(r)$ and $g_{ij} = \delta_{ij} + O(r^2)$, giving $\Hess(r^2/2) = g + O(r^2)$ uniformly in $p$. Writing $f := r^2/2$ on $B(p, R_0/2)$, differentiating $U_{p,\varepsilon} = \frac{1}{2}\varepsilon^2\log(2f + \varepsilon^2)$ yields
\[
  \Hess U_{p,\varepsilon} = \frac{\varepsilon^2}{r^2 + \varepsilon^2}\Hess f - \frac{2\varepsilon^2}{(r^2 + \varepsilon^2)^2}\diff f \otimes \diff f.
\]
Taking the trace over any two-plane $\sigma \in \Grass(T_x M)$ ($x \in B(p, R_0/2) \setminus \{p\}$) and using $\tr_\sigma g = 2$ and $\abs{\pr_\sigma \grad f}^2 = r^2\abs{\pr_\sigma\grad r}^2 \le r^2$, we obtain
\begin{align*}
  \tr_\sigma \Hess U_{p,\varepsilon}
  &= \varepsilon^2\left(\frac{2 + O(r^2)}{r^2 + \varepsilon^2} - \frac{2r^2\abs{\pr_\sigma\grad r}^2}{(r^2 + \varepsilon^2)^2}\right) \\
  &\ge \frac{2\varepsilon^4}{(r^2 + \varepsilon^2)^2} - C\varepsilon^2.
\end{align*}
By smoothness this extends to $x = p$. On the cutoff annulus $R_0/2 \le r \le R_0$, $\log(r^2 + \varepsilon^2)$ and its first two derivatives are bounded uniformly in $(p, \varepsilon)$ since $r \ge R_0/2$, so $\abs{\Hess U_{p,\varepsilon}} \le C\varepsilon^2$ there. On $B(p,\varepsilon)$ we have $r^2 + \varepsilon^2 < 2\varepsilon^2$, hence $2\varepsilon^4/(r^2+\varepsilon^2)^2 > 1/2$. Increasing $C \ge 1$ if necessary yields the global bound
\begin{equation}\label{eq:cost}
  \tr_\sigma \Hess U_{p,\varepsilon}(x) \ge \frac{1}{2}\mathbf{1}_{B(p,\varepsilon)}(x) - C\varepsilon^2
\end{equation}
for all $x \in M$ and $\sigma \in \Grass(T_x M)$.

Because $\HH^2(Z(g)) = 0$ and $Z(g)$ is compact, the definition of Hausdorff measure (enlarging small covering sets slightly to open geodesic balls) supplies a finite open cover $\{B(p_i, \varepsilon_i)\}_{i=1}^N$ of $Z(g)$ with $0 < \varepsilon_i < R_0/4$ and $C\sum_{i=1}^N \varepsilon_i^2 < 1/4$. Setting $u := \sum_{i=1}^N U_{p_i, \varepsilon_i} \in C^\infty(M)$, every point of $Z(g)$ lies in at least one ball $B(p_i, \varepsilon_i)$, so~\eqref{eq:cost} gives $\tr_\sigma \Hess u(x) > \frac{1}{2} - \frac{1}{4} = \frac{1}{4}$ for every $x \in Z(g)$ and $\sigma \in \Grass(T_x M)$.

Now consider $g_t := e^{-2tu} g$. Its Levi-Civita connection satisfies
\[
  \nabla^t_X Y - \nabla_X Y = -t\bigl(\diff u(X)Y + \diff u(Y)X - g(X,Y)\grad u\bigr).
\]
Evaluating the curvature tensor on a $g$-orthonormal basis of any two-plane $\sigma$ yields
\[
  e^{-2tu}\sec_{g_t}(\sigma) = \sec_g(\sigma) + t\,\tr_\sigma \Hess u - t^2\abs{\pr_{\sigma^\perp}\grad u}^2.
\]
The compact set of zero-curvature two-planes in $\Grass(TM)$ projects into $Z(g)$, so $\tr_\sigma \Hess u > 1/8$ on an open neighborhood $W \subset \Grass(TM)$ of this set. On $W$ we have $e^{-2tu}\sec_{g_t} \ge \frac{1}{8}t - C_1 t^2$, while on the compact complement $\Grass(TM)\setminus W$ the background curvature $\sec_g$ has a positive minimum. Since all coefficients are bounded on $\Grass(TM)$, there exists $t_0 > 0$ such that $\sec_{g_t} > 0$ everywhere for all $t \in (0, t_0)$.
\end{proof}

\subsection{Explicit product diffeomorphism \texorpdfstring{$M \cong L(5,2)\times S^3$}{M = L(5,2) x S3}}

Since $\zeta$ and $\zeta^2$ are primitive fifth roots of unity, no nonidentity power of $A$ fixes a unit vector in $\C^2$, so $\Gamma$ acts freely on $\cM$. Because $A \in \mathrm U(2)$ lies in a connected group, $(A, A)$ preserves orientation, and $M = \cM/\Gamma$ is a closed, connected, orientable six-manifold with $\pi_1(M) \cong \Z/5\Z$.

To identify $M$ explicitly, regard $(z, w) \in \C^2$ as the quaternion $z + w\mathbf j$ (with $\mathbf j z = \bar z \mathbf j$). Putting $a_* := \zeta^4$ and $b_* := \zeta^3$, we have
\[
  a_*(z + w\mathbf j)b_*^{-1} = \zeta^4 z \zeta^{-3} + \zeta^4 w \zeta^3 \mathbf j = \zeta z + \zeta^2 w\mathbf j = A(z, w).
\]
For $p = (z, w) \in \Sph$, define two real-analytic unit-quaternion maps $U, V : \Sph \to \Sph$ by
\[
  U(p) := \frac{\bar z + w^2\mathbf j}{\sqrt{\abs{z}^2 + \abs{w}^4}}, \qquad
  V(p) := \frac{\bar z^2 + \bar w\mathbf j}{\sqrt{\abs{z}^4 + \abs{w}^2}}.
\]
Both denominators are strictly positive on $\Sph$, and direct substitution of $Ap = (\zeta z, \zeta^2 w)$ gives $U(Ap) = a_* U(p)$ and $V(Ap) = b_* V(p)$, whence
\[
  U(Ap)^{-1}(Aq)V(Ap) = U(p)^{-1} a_*^{-1}(a_* q b_*^{-1}) b_* V(p) = U(p)^{-1} q V(p).
\]
Therefore the map
\[
  \Psi : M \longrightarrow L(5,2) \times \Sph, \qquad
  [p, q] \longmapsto \bigl([p],\; U(p)^{-1} q V(p)\bigr),
\]
is well defined, with well-defined inverse $([p], y) \mapsto [p, U(p) y V(p)^{-1}]$. Both maps are real-analytic in local lifts, giving a real-analytic diffeomorphism $M \cong L(5,2) \times \Sph$. For the metric construction below, the diagonal quotient presentation~\eqref{eq:cover} will be more convenient.

\subsection{Synge's topological obstruction}

Let $\hat g$ be any smooth Riemannian metric on $M$ and lift it to $\cM$. In any nontrivial free homotopy class $m \in \Z/5\Z \setminus \{0\}$, minimizing the lifted distance between $p_0 \in \cM$ and $(A, A)^m p_0$ yields a minimizing geodesic segment projecting to a shortest closed curve $\gamma$ in class $m$; it has positive length $\ell_\gamma > 0$ and is a smooth unit-speed closed geodesic, since any corner could be shortened locally. Parametrizing $\gamma$ by arclength on $[0, \ell_\gamma]$, parallel transport around $\gamma$ preserves the orientation of the five-dimensional normal space $\dot\gamma(0)^\perp$, hence belongs to $\SO(5)$ and fixes a unit normal vector. Parallel translation along $\gamma$ produces a smooth periodic parallel unit normal field $V$. Because nearby closed loops in class $m$ have energy at least $\ell_\gamma/2$, the second variation of energy in the variation $\exp_{\gamma(t)}(sV(t))$ satisfies
\begin{equation}\label{eq:index}
  0 \le I(V, V) = -\int_0^{\ell_\gamma} \ip{R(V, \dot\gamma)\dot\gamma}{V}\dd t = -\int_0^{\ell_\gamma} \sec_{\hat g}(V \wedge \dot\gamma)\dd t.
\end{equation}
If $\sec_{\hat g} > 0$, then $I(V, V) < 0$, a contradiction~\cite{Sy}. Thus $M$ admits no metric of everywhere positive sectional curvature.

\section{Background Submersion and Elimination of Family II}
\label{sec:background}

Write $\mathcal G := \Grass(T\cM)$ for the compact $14$-dimensional bundle of unoriented real two-planes tangent to $\cM$. We adopt the curvature convention
\[
  R(X, Y)Z := \nabla_X \nabla_Y Z - \nabla_Y \nabla_X Z - \nabla_{[X,Y]} Z, \qquad
  \mathcal K(X, Y) := \ip{R(X, Y)Y}{X},
\]
so that $\mathcal K(X, Y)$ is the sectional curvature numerator and the denominator is the Gram determinant $\abs{X}^2\abs{Y}^2 - \ip{X}{Y}^2$. Throughout, the second coefficient of a function of $s$ includes the Taylor factor $1/2$. For quick reference, Table~\ref{tab:notation} collects the standing symbols used across Sections~\ref{sec:background}--\ref{sec:geodesics}.

\begin{table}[ht]
\centering
\small
\begin{tabular}{@{}ll@{\qquad}ll@{}}
\toprule
Symbol & Meaning & Symbol & Meaning \\
\midrule
$\cM, M, \Gamma$ & $\Sph\times\Sph$, $\cM/\Gamma$, $\langle(A,A)\rangle\cong\Z/5\Z$ & $r, u, \ell$ & Cylinder coords ($0<r<\ell=\pi/2$) \\
$\mathcal G, \D_{\mathrm I}, \D_{\mathrm{II}}$ & $\Grass(T\cM)$ and zero loci of $g_0$ & $v, a, \tilde a$ & $\cos^2 r$, $1+4v$, $5-4v$ \\
$T_L, \mathcal G_L$ & Flat torus $C_L\times C_L$ and its Gauss image & $\lambda, \mu, \omega$ & Normal warpings and connection coeff. \\
$g_0, H, h, k$ & Terms of $g_{\delta,s}=g_0+\delta H+sh+s^2k$ & $\xx, \yy$ & Global vectors $(p\pm q)/2$ on $\cM$ \\
$b, c^2$ & Cheeger scale $b=4$, $c^2=1/(1+b)=1/5$ & $\Q_1, \Q_2, \Q_\pm$ & Equivariant quadratic maps; $\Q_1\pm\Q_2$ \\
$e_1, e_2$ & $\partial_u, \partial_r$ along regular $T_L$ & $F_i, F_\pm, \rho$ & Normal projections; $\rho^2=\abs{F_+}^2+\abs{F_-}^2$ \\
$W_1, W_2$ & Normal tilts $(e_1+W_1, e_2+W_2)$ & $\xi, \eta$ & Complex invariants of $L\in\Grass(\R^4)$ \\
$\Delta, \Lambda, \phi, \psi$ & Radial $v$-profiles in $h_\Q$ & $R(r), \bar R$ & Reduced radial profile and mean $>0$ \\
$p_1, p_2$ & Regular $r$-profiles in~\eqref{eq:profile} & $b_\pm, \beta, K_x$ & Redistribution profiles and trace form \\
\bottomrule
\end{tabular}
\caption{Standing notation for the metric construction in Sections~\ref{sec:background}--\ref{sec:geodesics}.}
\label{tab:notation}
\end{table}

\subsection{Transverse reduction}

A perturbation can raise curvature along every initially flat plane while displacing the minimum to a nearby plane (possibly at a shifted base point) with negative curvature. Minimizing along transverse disks in $\mathcal G$ controls both effects simultaneously.

\begin{lemma}[Transverse reduction]\label{lem:reduction}
Let $F_s$ be a smooth family of real-valued functions on a manifold, and let $\D$ be a compact embedded submanifold of minima of $F_0$ with $F_0|_{\D} = 0$ whose transverse Hessian $\nabla^2 F_0$ is positive definite along $\D$. Fix a smooth tubular chart $(\tau, V)$ around $\D$. For sufficiently small fixed disk radius $r_0 > 0$ and then all sufficiently small $\abs{s}$, the minimum of $F_s$ on each disk $\abs{V} \le r_0$ is attained at a unique interior point depending smoothly on $(s, \tau)$. If $\partial_s F_s|_{s=0} = 0$ along $\D$ and the joint quadratic Taylor polynomial in $(s, V)$ at $(0, 0)$ is $s^2 a_\tau + 2s\lambda_\tau^t V + V^t B_\tau V$, then uniformly on $\D$,
\begin{equation}\label{eq:schur}
  \min_{\abs{V}\le r_0} F_s(\tau, V) = s^2\bigl(a_\tau - \lambda_\tau^t B_\tau^{-1}\lambda_\tau\bigr) + O(s^3).
\end{equation}
This coefficient is independent of the choice of transverse complement to $T_\tau\D$.
\end{lemma}

\begin{proof}
In tubular coordinates around $\tau \in \D$, the $V$-gradient of $F_s$ vanishes at $(0,0)$ with invertible $V$-linearization $2B_\tau$. The implicit function theorem and compactness yield a unique smooth minimizer $V(s, \tau) = -sB_\tau^{-1}\lambda_\tau + O(s^2)$ on uniformly small strictly convex disks, and substitution gives~\eqref{eq:schur}. Since $\nabla^2 F_0$ and $\diff(\partial_s F_s|_{s=0})$ vanish on $T_\tau\D$, the joint quadratic polynomial descends modulo $T_\tau\D$, proving slice independence. The same proof depends smoothly on auxiliary parameters.
\end{proof}

We call $a_\tau - \lambda_\tau^t B_\tau^{-1}\lambda_\tau$ the \emph{reduced second coefficient}. Translating $V$ by a linear multiple of $s$ leaves it unchanged, and multiplying $F_s$ by a smooth positive factor scales it by that factor's value at $(0,0)$. We may therefore minimize curvature numerators and divide by the background Gram determinant afterward.

\subsection{The background Cheeger submersion}

Give $\mathfrak{so}(4)$ the bi-invariant inner product $Q(X, Y) := -\frac{1}{2}\tr(XY)$, under which a simple unit rotation has norm $1$. Identifying covectors with vectors via the unit round product metric on $\cM = \Sph \times \Sph$, define at $(p, q) \in \cM$ the infinitesimal action $\A : \mathfrak{so}(4) \to T_{(p,q)}\cM$ and its adjoint $\A^*$ by
\[
  \A Z := (Zp, Zq), \qquad \A^*(a, d) = p \wedge a + q \wedge d, \qquad (p \wedge a)v := a\ip{p}{v} - p\ip{a}{v}.
\]
Define the Cheeger-deformed background metric $g_0$~\cite{Ch} by its cometric
\begin{equation}\label{eq:background}
  g_0^{-1} := 2I + b\A\A^*, \qquad b := 4.
\end{equation}
Equivalently, $g_0$ is the Riemannian submersion metric of $(p, q, \mathsf{O}) \mapsto (\mathsf{O}p, \mathsf{O}q)$ on $(\Sph\times\Sph, \frac{1}{2}g_{\mathrm{round}}) \times (\SO(4), \frac{1}{b}Q)$. It is invariant under diagonal $\mathrm O(4)$ transformations and independent sign changes $(p, q) \mapsto (\pm p, \pm q)$. By O'Neill's formula~\cite{ON}, $\sec_{g_0} \ge 0$ everywhere: for horizontal lifts $X, Y$, writing $D_X Y := \frac{1}{2}[X, Y]^{\mathrm{vert}}$, the base numerator is $\mathcal K_{\mathrm{prod}} + 3\abs{D_X Y}^2$, and on the bi-invariant group factor $\mathcal K_G(Z_1, Z_2) = \frac{1}{4b}\norm{[Z_1, Z_2]}^2$.

\begin{prop}[Zero-plane families of $g_0$]\label{prop:families}
The zero set of $\sec_{g_0}$ in $\mathcal G$ is the disjoint union of two compact embedded six-dimensional submanifolds $\D_{\mathrm I}$ and $\D_{\mathrm{II}}$, given by the Gauss images of the totally geodesic flat two-tori
\[
  \text{Family I: } T_L = C_L \times C_L, \qquad
  \text{Family II: } C_L \times C_{L^\perp},
\]
as $L$ ranges over $\Grass(\R^4)$. In particular, writing $\mathcal G_L := \{(p, q, T_{(p,q)}T_L) : (p, q) \in T_L\}$ for the Gauss image of each $T_L$, we have the disjoint decomposition $\D_{\mathrm I} = \bigsqcup_{L \in \Grass(\R^4)} \mathcal G_L$. Along both $\D_{\mathrm I}$ and $\D_{\mathrm{II}}$, the transverse Hessian of $\sec_{g_0}$ is positive definite.
\end{prop}

\begin{proof}
At the slice $(p, q, I_4)$, a covector pair $(a, d) \in T_p\Sph \times T_q\Sph$, viewed as a tangent vector via $g_0^{-1}$, has horizontal lift $\bigl(2a,\; 2d,\; b(p\wedge a + q\wedge d)\bigr)$. If a tangent two-plane is flat for $g_0$, nonnegativity of O'Neill's terms forces both sphere exterior products to vanish; hence each sphere projection has rank at most $1$ while their combined rank is $2$, so the covector plane has a basis $(a, 0), (0, d)$ with $\abs{a} = \abs{d} = 1$, and vanishing group curvature requires $[p\wedge a, q\wedge d] = 0$.

Any skew operator commuting with the rank-two rotation $p\wedge a$ preserves $L := \Span(p, a)$ and $L^\perp$. Since $q\wedge d$ has rank two, precisely one of its two blocks on $L$ and $L^\perp$ is nonzero, so $\Span(q, d)$ equals either $L$ (Family~I) or $L^\perp$ (Family~II). In both cases~\eqref{eq:background} preserves $\Span\{(a,0),(0,d)\}$, so the tangent plane agrees with that of $C_L\times C_L$ or $C_L\times C_{L^\perp}$. Conversely, if $S_L \in \mathrm O(4)$ is reflection across $L$, then $C_L\times C_L$ and $C_L\times C_{L^\perp}$ are fixed sets of the isometries $(S_L, S_L)$ and $(S_L, -S_L)$, hence totally geodesic, and~\eqref{eq:background} is constant in circle angles on each torus, hence flat. Since $(p, \R a)$ determines $L = \Span(p, a)$ smoothly, $\D_{\mathrm I}$ and $\D_{\mathrm{II}}$ are compact, disjoint, embedded six-dimensional submanifolds of $\mathcal G$.

To prove transverse nondegeneracy (codimension $14 - 6 = 8$), recall that for a sum of squares $\sum_\alpha f_\alpha^2$ vanishing on $\D$, the Hessian has rank at least $r$ whenever the differentials $\{\diff f_\alpha\}$ span rank $r$. By O'Neill's formula on the horizontal lifts $\bigl(2a_i, 2d_i, b(p\wedge a_i + q\wedge d_i)\bigr)$ ($i = 1, 2$), the curvature numerator is a sum of nonnegative squares bounded below by a positive constant multiple of $\abs{a_1\wedge a_2}^2 + \abs{d_1\wedge d_2}^2 + \norm{[p\wedge a_1 + q\wedge d_1,\; p\wedge a_2 + q\wedge d_2]}^2$. Near a split covector plane $\Span\{(a_0, 0), (0, d_0)\}$, local orthonormal trivializations of $T\Sph$ represent each nearby plane uniquely by a basis $(a_1, d_1) = (a_0 + u_1, v_1)$ and $(a_2, d_2) = (u_2, d_0 + v_2)$ with $u_1, u_2 \perp a_0$ and $v_1, v_2 \perp d_0$. At $(u_1, v_1, u_2, v_2) = 0$, the differentials of $a_1 \wedge a_2$ and $d_1 \wedge d_2$ equal $a_0 \wedge \dot u_2$ and $\dot v_1 \wedge d_0$; since $\dot u_2$ ranges over the two-dimensional space $a_0^\perp \subset T_p\Sph$ and $\dot v_1$ over $d_0^\perp \subset T_q\Sph$, these differentials have joint rank $2 + 2 = 4$ and cut out the $10$-dimensional split locus $\{u_2 = 0,\; v_1 = 0\}$.

Restricting to this split locus (where $a_1\wedge a_2$ and $d_1\wedge d_2$ vanish identically), the map $(p, \R a, q, \R d) \mapsto (\Span(p, a), \Span(q, d))$ is a submersion onto $\Grass(\R^4)\times\Grass(\R^4)$ at every point, including $\{p = \pm q\}$, since the two sphere factors vary independently. Holding $L = \Span(p, a)$ fixed, varying $\Span(q, d)$ perturbs $q\wedge d$ across all four-dimensional mixed skew matrices with lower-left block $Z : L \to L^\perp$. Letting $J_L$ denote the invertible restriction of $p\wedge a$ to $L$, the lower-left block of $[p\wedge a, \begin{psmallmatrix}0 & -Z^t \\ Z & 0\end{psmallmatrix}]$ is $-Z J_L$, so bracketing with $p\wedge a$ is injective on this four-dimensional space. Thus $[p\wedge a, q\wedge d]$ adds four independent differentials tangent to the split locus, giving total rank $4 + 4 = 8$. The remaining nonnegative term $3\abs{D_X Y}^2$ cannot reduce this rank.
\end{proof}

\subsection{Eliminating Family II}
\label{sec:familyII}

Along Family~I the four vectors $(p, q, a, d)$ lie in one two-plane $L$, whereas along Family~II they form an orthonormal basis of $\R^4$. Setting $t := \ip{p}{q}$, define the real-analytic, diagonal-$\SO(4)$-invariant symmetric two-tensor $H$ with vanishing pure blocks and mixed block
\begin{equation}\label{eq:H_def}
  H\bigl((a, 0), (0, d)\bigr) := t\,\det(p, q, a, d), \qquad g_\delta := g_0 + \delta H.
\end{equation}
Along every torus $T_L$ in Family~I, $H$ vanishes identically wherever $p, q, a, d \in L$; since $\det S_L = +1$, $(S_L, S_L)$ remains an isometry of $g_\delta$ and every $T_L$ stays totally geodesic and flat.

\begin{prop}\label{prop:onlyone}
For all sufficiently small $\delta \neq 0$, $g_\delta$ has $\sec_{g_\delta} \ge 0$ everywhere, its zero-curvature two-planes are precisely $\D_{\mathrm I}$, and the transverse Hessian of $\sec_{g_\delta}$ remains positive definite along $\D_{\mathrm I}$.
\end{prop}

\begin{proof}
Fix a plane in $\D_{\mathrm{II}}$ represented by an orthonormal frame $(p, q, a, d)$ with $\varepsilon_0 := \det(p, q, a, d) \in \{\pm 1\}$ and great-circle velocities $a \in T_p\Sph$, $d \in T_q\Sph$. Extending $(p, q, a, d)$ along $C_L \times C_{L^\perp}$ (rotating $a$ with $p$ in $L$ and $d$ with $q$ in $L^\perp$), define
\[
  E := (a, 0), \quad F := (0, d), \quad U := (d, 0), \quad V := (0, a), \quad N := (q, p), \quad B := (q, -p).
\]
By~\eqref{eq:background}, $\A(p\wedge a) = E$, $\A(q\wedge d) = F$, $\A^* N = 0$, and $\A(p\wedge q) = B$ with $\A^* B = 2(p\wedge q)$. Thus the six fields are mutually $g_0$-orthogonal with squared lengths
\[
  \abs{E}^2 = \abs{F}^2 = \abs{U}^2 = \abs{V}^2 = m_0 := \frac{1}{2+b}, \qquad
  \abs{N}^2 = 1, \qquad
  \abs{B}^2 = c^2 := \frac{1}{1+b}.
\]
For any $W = (v_1, v_2)$, $\diff t(W) = \ip{W}{N}_{\mathrm{round}} = g_0(2N, W)$, so $\grad_{g_0} t = 2N$. Because $t \equiv 0$ on $C_L \times C_{L^\perp}$ and $H(E, E) = H(F, F) \equiv 0$, Koszul's formula gives the exact second fundamental form
\begin{equation}\label{eq:II_delta}
  \II_\delta(E, E) = \II_\delta(F, F) = 0, \qquad
  \II_\delta(E, F) = -\delta\varepsilon_0 N,
\end{equation}
since $E(H(F, W)) = F(H(E, W)) = 0$ at $t = 0$, leaving $2g_0(\II_\delta(E, F), W) = -\delta\varepsilon_0 g_0(2N, W)$. By Gauss's equation, the curvature numerator on $\Span\{E, F\}$ equals $\delta^2$.

\smallskip\noindent\emph{Symmetry reduction.} Consider the two reflections of $\R^4$ negating $a$ or $d$ individually while fixing the remaining three vectors of $(p, q, a, d)$. Each fixes $(p, q)$ and $\Span\{E, F\}$, preserves $g_0$, and reverses $H$. Thus the linear $\delta$-gradient of the curvature numerator lies in their joint $(-,-)$ eigenspace. Under the $g_0$-orthogonal splitting into base motions and tilts into $\Span\{E, F\}^\perp = \Span\{U, V, N, B\}$, base motions carry no $(-,-)$ component, $N, B$ are fixed, and $U, V$ carry the characters of $F, E$; hence the $(-,-)$ tilt subspace is spanned by $E \mapsto U$ and $F \mapsto V$. Simultaneously rotating $a$ and $d$ in $\Span\{a, d\}$ while fixing $(p, q)$ rotates $L$ and $L^\perp$ along a curve inside $\D_{\mathrm{II}}$, placing $(E \mapsto U, F \mapsto -V)$ in $T\D_{\mathrm{II}}$. By Lemma~\ref{lem:reduction}, it suffices to minimize over the single tilt $E \mapsto E + \nu U$ ($\nu \in \R$).

\smallskip\noindent\emph{Normal derivatives and Jacobi cost.} Let $\nabla^\perp$ denote the normal connection of $C_L \times C_{L^\perp}$ in $(\cM, g_0)$. We claim that at the reference point,
\begin{equation}\label{eq:IIconn}
  \nabla^\perp_F N = 2m_0 U, \qquad
  \nabla^\perp_F B = \frac{c^2}{2m_0}U, \qquad
  \nabla^\perp_F U = -2m_0^2 N - \frac{1}{2}B.
\end{equation}
The reflection negating $a$ (fixing $p, q, d$) fixes $F, U, N, B$ and negates $V$, restricting $\nabla^\perp_F N, \nabla^\perp_F B$ to $\Span\{U, N, B\}$; the reflection negating $d$ (fixing $p, q, a$) fixes $N, B$ and negates $F, U$, ruling out $N, B$ as well. Hence $\nabla^\perp_F N, \nabla^\perp_F B \in \Span\{U\}$, and metric compatibility yields the third formula from the first two. Let $K_1, K_2, K_3$ be the diagonal $\SO(4)$-Killing fields generated by $p_0\wedge q_0$, $p_0\wedge d_0$, and $q_0\wedge d_0$, with values $B, U, F$ at $\theta = 0$. Along the $F$-circle $q(\theta) = \cos\theta\,q_0 + \sin\theta\,d_0$ (fixing $p = p_0$), direct evaluation gives $K_1(\theta) = \cos\theta\,B(\theta) - \sin\theta\,U(\theta)$ and $K_2(\theta) = \cos\theta\,U(\theta) + \sin\theta\,B(\theta)$, so $\nabla_F K_1 = \nabla_F B - U$ and $\nabla_F K_2 = \nabla_F U + B$ at $\theta = 0$. Since $[p_0\wedge q_0, p_0\wedge d_0] = q_0\wedge d_0$, the left-action bracket relation yields $[K_1, K_2] = -\A(q_0\wedge d_0) = -F$. By the Killing equation,
\[
  -m_0 = \ip{[K_1, K_2]}{F} = \ip{\nabla_F K_1}{K_2} - \ip{\nabla_F K_2}{K_1} = 2\ip{\nabla^\perp_F B}{U} - m_0 - c^2,
\]
giving $2\ip{\nabla^\perp_F B}{U} = c^2$. For the first identity, extend $N$ globally by $(q - tp, p - tq) = \frac{1}{2}\grad_{g_0} t$, commuting with $K_2$ and $K_3$; hence $2\ip{\nabla_F N}{U} = 2\ip{\nabla_{K_3} N}{K_2} = 2\ip{\nabla_N K_3}{K_2} = N(g_0(K_3, K_2))$. Moving along velocity $N = (q_0, p_0)$ for small time $u$ gives $(p(u), q(u)) = (p_0 + u q_0, q_0 + u p_0) + O(u^2)$, so $t(u) = 2u + O(u^2)$, $K_2 = (d_0, u d_0) + O(u^2)$, and $K_3 = (u d_0, d_0) + O(u^2)$. Since $\A^*(d_0, 0) = p_0\wedge d_0 + u\,q_0\wedge d_0 + O(u^2)$ and $\A^*(0, d_0) = q_0\wedge d_0 + u\,p_0\wedge d_0 + O(u^2)$, their $Q$-inner product is $2u + O(u^2)$, so on $\Span\{(d_0, 0), (0, d_0)\}$ the cometric is $\begin{psmallmatrix}1/m_0 & 2bu \\ 2bu & 1/m_0\end{psmallmatrix} + O(u^2)$. Inverting and pairing yields
\[
  g_0(K_3, K_2) = (2m_0 - 2bm_0^2)u + O(u^2) = 4m_0^2 u + O(u^2),
\]
using $1 - bm_0 = 2m_0$, so $2\ip{\nabla_F N}{U} = 4m_0^2$, completing~\eqref{eq:IIconn}.

Since $K_2 = \cos\theta\,U + \sin\theta\,B$ is a Jacobi field along the $F$-circle, $0 = \nabla_F^2 K_2 + R(K_2, F)F$ at $\theta = 0$ gives
\[
  \ip{R(U, F)F}{U} = \ip{U - 2\nabla^\perp_F B - (\nabla^\perp_F)^2 U}{U} = m_0 - \frac{3}{4}c^2 + 4m_0^4 =: P_{\mathrm{II}}.
\]
By Codazzi for $g_\delta$ ($\nabla^{\perp,\delta} = \nabla^\perp + O(\delta)$), $\ip{R^\delta(E, F)F}{U} = \ip{-\nabla^{\perp,\delta}_F \II_\delta(E, F)}{U} = 2\delta\varepsilon_0 m_0^2 + O(\delta^2)$. On $(E + \nu U, F)$ the quadratic numerator is
\[
  \delta^2 + 4\varepsilon_0 m_0^2\delta\nu + P_{\mathrm{II}}\nu^2
  = P_{\mathrm{II}}\left(\nu + \frac{2\varepsilon_0 m_0^2}{P_{\mathrm{II}}}\delta\right)^2
    + \left(1 - \frac{4m_0^4}{P_{\mathrm{II}}}\right)\delta^2.
\]
For any scale $b > 2$, we have $P_{\mathrm{II}} - 4m_0^4 = m_0 - \frac{3}{4}c^2 = \frac{b-2}{4(b+1)(b+2)} > 0$; for our choice $b = 4$ ($m_0 = 1/6$, $c^2 = 1/5$),
\[
  P_{\mathrm{II}} = \frac{8}{405}, \qquad
  1 - \frac{4m_0^4}{P_{\mathrm{II}}} = \frac{27}{32} > 0.
\]
By Lemma~\ref{lem:reduction} and compactness, $\sec_{g_\delta} > 0$ on a fixed neighborhood of $\D_{\mathrm{II}}$ for small $\delta \neq 0$.

Along each $\mathcal G_L \subset \D_{\mathrm I}$, the isometry $(S_L, S_L)$ fixes $T_L$ pointwise (where $\sec_{g_\delta}|_{\mathcal G_L} \equiv 0$) and acts as $-I$ on both $(TT_L)^\perp$ and $\operatorname{Hom}(TT_L, (TT_L)^\perp)$, so $\diff(\sec_{g_\delta}) = 0$ on the regular part of $\mathcal G_L$ and hence everywhere on $\mathcal G_L$ by continuity. Because the transverse Hessian along $\D_{\mathrm I}$ stays positive definite for small $\delta$, strict fiber convexity leaves $\D_{\mathrm I}$ as the exact zero locus of $g_\delta$.
\end{proof}

\section{Coordinates and Normal Geometry along Family I}
\label{sec:coords}

In Sections~\ref{sec:coords}--\ref{sec:redistribution} we compute the reduced second coefficient at $\delta = 0$; transverse nondegeneracy along $\D_{\mathrm I}$ allows reintroducing small $\delta \neq 0$ in Section~\ref{sec:uniform}.

\subsection{Regular cylinder coordinates}

\begin{figure}[ht]
\centering
\begin{tikzpicture}[>=Stealth,scale=.88]
  \fill[tint] (0,0)--(2.4,0)--(2.4,2.4)--cycle;
  \fill[tint] (0,0)--(2.4,2.4)--(0,2.4)--cycle;
  \draw[muted] (0,0) rectangle (2.4,2.4);
  \draw[ink,very thick] (0,0)--(2.4,2.4);
  \draw[accent,very thick,dashed] (0,1.2)--(1.2,2.4) (1.2,0)--(2.4,1.2);
  \node[below] at (1.2,0) {$\theta_1$};
  \node[left] at (0,1.2) {$\theta_2$};
  \node[below left] at (0,0) {$0$};
  \node[above] at (1.2,2.45) {$T_L$};
  \draw[->,muted] (3,1.2)--(4.7,1.2);
  \foreach \x/\a in {5.35/+,9.25/-}{
    \fill[tint] (\x,0) rectangle ++(3.1,2.4);
    \draw[muted,dotted] (\x,0)--++(0,2.4) (\x+3.1,0)--++(0,2.4);
    \draw[ink,very thick] (\x,0)--++(3.1,0);
    \draw[accent,very thick,dashed] (\x,2.4)--++(3.1,0);
    \node[below] at (\x+1.55,0) {$p=q$};
    \node[above] at (\x+1.55,2.4) {$p=-q$};
    \node at (\x+1.55,1.2) {$\theta_1-\theta_2=\a 2r$};}
  \node[left,font=\footnotesize] at (5.35,2.4) {$\pi/2$};
  \draw[->,muted] (5.04,.15)--node[left] {$r$}(5.04,2.07);
\end{tikzpicture}
\caption{Cutting $T_L$ along $p = q$ and $p = -q$ yields two open regular cylinders indexed by $\varepsilon \in \{+1, -1\}$, with periodic coordinate $u = \frac{\varepsilon}{2}(\theta_1 + \theta_2)$ and $r = \frac{\varepsilon}{2}(\theta_1 - \theta_2) \in (0, \pi/2)$.}
\label{fig:cylinders}
\end{figure}
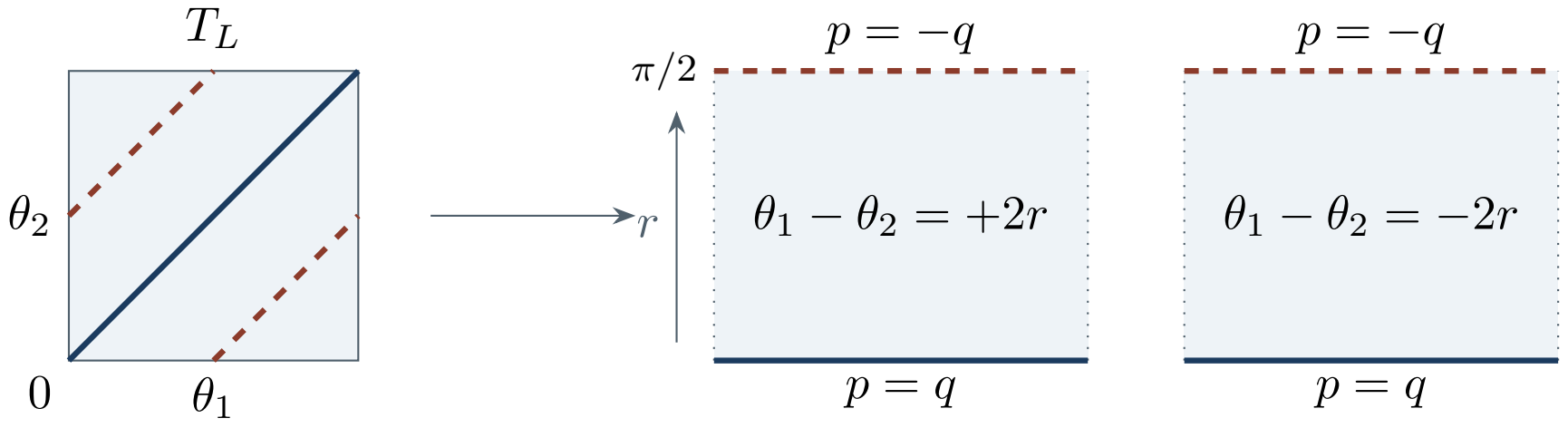

Set $\ell := \pi/2$. Call $(p, q) \in \cM$ \emph{regular} if $p \neq \pm q$. Every regular point lies on a unique diagonal torus $T_L$ ($L = \Span(p, q)$) and admits the representation
\begin{equation}\label{eq:reg_coords}
  p = \cos r\,x + \sin r\,y, \qquad q = \cos r\,x - \sin r\,y, \qquad
  0 < r < \ell, \quad \abs{x} = \abs{y} = 1, \quad x \perp y,
\end{equation}
with $L = \Span(x, y)$. Parametrizing $(x, y)$ in $L$ by an angle $u$ with $x_u = y$, $y_u = -x$, the coordinate fields $e_1 := \partial_u$ and $e_2 := \partial_r$ commute and span $T_{(p,q)}T_L$. In terms of circle angles $(\theta_1, \theta_2)$ for a fixed oriented orthonormal basis of $L$, cutting $T_L$ along $\{p = q\}$ ($r = 0$) and $\{p = -q\}$ ($r = \ell$) separates $T_L$ into two open cylinders indexed by an orientation sign $\varepsilon \in \{+1, -1\}$, on which compatible angle lifts satisfy $\theta_1 = \varepsilon(u + r)$ and $\theta_2 = \varepsilon(u - r)$---equivalently, $u = \frac{\varepsilon}{2}(\theta_1 + \theta_2)$ and $r = \frac{\varepsilon}{2}(\theta_1 - \theta_2) \in (0, \ell)$ (Figure~\ref{fig:cylinders}).

Write $v := \cos^2 r \in [0, 1]$, $a := 1 + 4v$, and $\tilde a := 5 - 4v = 1 + 4\sin^2 r$. Because $e_1, e_2$ each have round squared norm $2$, while $\A\A^*$ has eigenvalues $2, 0$ on $e_1, e_2$,~\eqref{eq:background} yields
\[
  g_0|_{T_L} = c^2 \diff u^2 + \diff r^2, \qquad c^2 = \frac{1}{1+b} = \frac{1}{5}.
\]
Similarly, perturbing $(x, y)$ by $(v_1, v_2) \in L^\perp \times L^\perp$ produces a normal tangent vector whose two orthogonal summands $(v_1, v_1)\cos r$ and $(v_2, -v_2)\sin r$ are eigenvectors of $\A\A^*$ with eigenvalues $2\cos^2 r$ and $2\sin^2 r$ and round squared norms $2\cos^2 r\abs{v_1}^2$ and $2\sin^2 r\abs{v_2}^2$. Its $g_0$-squared norm is therefore $\lambda(r)^2\abs{v_1}^2 + \mu(r)^2\abs{v_2}^2$, where
\begin{equation}\label{eq:warp}
  \lambda(r) := \frac{\cos r}{\sqrt{a}}, \qquad
  \mu(r) := \frac{\sin r}{\sqrt{\tilde a}}.
\end{equation}
Dividing a curvature numerator in $(e_1, e_2)$ by the background Gram determinant $c^2 = 1/5$ gives sectional curvature. To check real-analyticity across the singular loci $r = 0$ ($p = q$) and $r = \ell$ ($p = -q$), we use the globally smooth vectors on $\cM$:
\begin{equation}\label{eq:XY_global}
  \xx := \frac{p+q}{2} = \cos r\,x, \qquad
  \yy := \frac{p-q}{2} = \sin r\,y, \qquad
  v = \abs{\xx}^2 = \cos^2 r, \qquad
  1 - v = \abs{\yy}^2 = \sin^2 r.
\end{equation}

\subsection{Normal connection and the cost of tilting}

Work in one Euclidean unit normal direction $n \in L^\perp$ at a time, and denote by $X_n, Y_n$ (abbreviated $X, Y$) the $g_0$-orthonormal normal fields corresponding to $(n/\lambda, 0)$ and $(0, n/\mu)$. For any linear map $Z : L \to L^\perp$, the diagonal $\SO(4)$-rotation with mixed block $Z$ restricts along $T_L$ to the Jacobi field
\[
  V_Z := X_{\lambda Zx} + Y_{\mu Zy},
\]
extended linearly in $n$. Exponentiating mixed rotations around a fixed plane $L_0$ turns $(u, r, Z)$ into local coordinates around $T_{L_0}$ in which $V_Z = \partial_Z|_{Z=0}$ commutes with $e_1, e_2$. Define the complex structure $J$ on $\Span\{X_n, Y_n\}$ by $J(X) := Y$, $J(Y) := -X$.

\begin{lemma}[Normal connection and curvature operators]\label{lem:normal_conn}
Along any regular cylinder of $T_L$ in $(\cM, g_0)$, the normal connection $\nabla^\perp$ is given in $\{X_n, Y_n\}$ by
\begin{equation}\label{eq:omega}
  \nabla^\perp_2 = \partial_r, \qquad
  \nabla^\perp_1 = \partial_u + \omega J, \qquad
  \omega := \frac{\lambda^2 + \mu^2 - c^2}{2\lambda\mu} = \frac{12}{5}\lambda\mu.
\end{equation}
Setting $\RR_{ij}W := (R(W, e_i)e_j)^\perp$ and denoting $\partial_r$ by primes, we have
\begin{equation}\label{eq:Rij}
\begin{aligned}
  \RR_{11} &= \diag\bigl(1 + \omega^2 - 2\omega\mu/\lambda,\; 1 + \omega^2 - 2\omega\lambda/\mu\bigr), \qquad
  \RR_{22} = \diag\bigl(-\lambda''/\lambda,\; -\mu''/\mu\bigr), \\
  \RR_{12} &= \begin{pmatrix} 0 & (-\lambda' + \omega\mu')/\mu \\ (\mu' - \omega\lambda')/\lambda & 0 \end{pmatrix}, \qquad
  \RR_{21} = \RR_{12}^t.
\end{aligned}
\end{equation}
\end{lemma}

\begin{proof}
Reflections in $L^\perp$ decouple orthogonal normal directions. Exchanging $(p, q)$ together with $y \mapsto -y$ reverses $u$, fixes the $r$-curve, fixes $X$, and negates $Y$, forcing $\nabla^\perp_2 X = \nabla^\perp_2 Y = 0$.

For $\nabla^\perp_1$, let $K_1, K_2$ be the diagonal $\SO(4)$-Killing fields generated by $x_0 \wedge n$ and $y_0 \wedge n$. Along $x(u) = \cos u\,x_0 + \sin u\,y_0$, $y(u) = -\sin u\,x_0 + \cos u\,y_0$, they restrict to $K_1 = \cos u\,\lambda X - \sin u\,\mu Y$ and $K_2 = \sin u\,\lambda X + \cos u\,\mu Y$. Since $[x_0\wedge n, y_0\wedge n] = x_0\wedge y_0$, the left-action bracket relation gives $[K_1, K_2] = -\A(x_0\wedge y_0) = -e_1$. Writing $\nabla^\perp_1 X = \omega Y$, $\nabla^\perp_1 Y = -\omega X$, differentiating at $u = 0$ yields $\nabla_1 K_1 = (\lambda\omega - \mu)Y$ and $\nabla_1 K_2 = (\lambda - \mu\omega)X$. The Killing identity gives
\[
  -c^2 = \ip{[K_1, K_2]}{e_1} = \ip{\nabla_1 K_1}{K_2} - \ip{\nabla_1 K_2}{K_1} = 2\lambda\mu\omega - \lambda^2 - \mu^2,
\]
whence $\omega = \frac{\lambda^2 + \mu^2 - c^2}{2\lambda\mu}$. Substituting~\eqref{eq:warp} and $c^2 = 1/5$ yields $\lambda^2 + \mu^2 - \frac{1}{5} = \frac{24v(1-v)}{5a\tilde a} = \frac{24}{5}\lambda^2\mu^2$, so $\omega = \frac{12}{5}\lambda\mu$.

Because every rotated torus $T_{L_t}$ is totally geodesic in $g_0$, the Jacobi operator $(\JJ W)_{ij} := \nabla^\perp_i \nabla^\perp_j W + \RR_{ij} W$ annihilates every $V_Z = \lambda X_{Zx} + \mu Y_{Zy}$. Using $(Zx)_u = Zy$, $(Zy)_u = -Zx$, and~\eqref{eq:omega}, direct differentiation gives
\begin{align*}
  \nabla^\perp_1 V_Z &= (\lambda - \omega\mu)X_{Zy} + (\omega\lambda - \mu)Y_{Zx}, \qquad
  (\nabla^\perp_2)^2 V_Z = \lambda'' X_{Zx} + \mu'' Y_{Zy}, \\
  \nabla^\perp_1 \nabla^\perp_2 V_Z &= (\lambda' - \omega\mu')X_{Zy} + (\omega\lambda' - \mu')Y_{Zx}, \\
  (\nabla^\perp_1)^2 V_Z &= -\bigl((1+\omega^2)\lambda - 2\omega\mu\bigr)X_{Zx} - \bigl((1+\omega^2)\mu - 2\omega\lambda\bigr)Y_{Zy}.
\end{align*}
Evaluating $\RR_{ij} V_Z = -\nabla^\perp_i \nabla^\perp_j V_Z$ at $(Zx, Zy) = (n, 0)$ (where $V_Z = \lambda X_n$) and $(Zx, Zy) = (0, n)$ (where $V_Z = \mu Y_n$) produces~\eqref{eq:Rij}.
\end{proof}

Now consider a pure normal tilt $(e_1 + W_1, e_2 + W_2)$ with $W_1, W_2 \in T_{(p,q)}^\perp T_L$. Because $T_L$ is flat and totally geodesic in $g_0$, Gauss and Codazzi give $R(e_1, e_2)e_i = 0$ ($i = 1, 2$), so the constant and linear terms of $\mathcal K(e_1 + W_1, e_2 + W_2)$ in $(W_1, W_2)$ vanish. Using pair symmetries and the algebraic Bianchi identity, $\ip{R(W_1, e_2)W_2}{e_1} = -\ip{\RR_{21}W_1}{W_2}$ and $\ip{R(e_1, e_2)W_2}{W_1} = \ip{R(e_1, W_2)e_2 - R(e_2, W_2)e_1}{W_1} = \ip{(\RR_{12} - \RR_{21})W_1}{W_2}$, so the homogeneous quadratic part of $\mathcal K(e_1 + W_1, e_2 + W_2)$ is given by
\begin{equation}\label{eq:tilt}
  \ip{\RR_{22} W_1}{W_1} + \ip{\RR_{11} W_2}{W_2} + 2\ip{(\RR_{12} - 2\RR_{21})W_1}{W_2}.
\end{equation}
At regular points the projection $\D_{\mathrm I} \to \cM$ is locally a diffeomorphism, so pure tilts $(W_1, W_2)$ form a genuine transverse complement to $T\D_{\mathrm I}$. Moreover, because $\RR_{11}, \RR_{22}$ are diagonal and $\RR_{12}, \RR_{21}$ are off-diagonal in $\{X_n, Y_n\}$, the four tilt variables split into two completely decoupled pairs $(W_1^Y, W_2^X)$ and $(W_1^X, W_2^Y)$ for each normal direction $n \in L^\perp$.

\section{An Analytic Perturbation with Positive Mean}
\label{sec:mean}

To decouple the angular dependence on $L \in \Grass(\R^4)$ from the radial average along $r \in [0, \ell]$, let $\Q : \R^4 \to \R^4$ be any homogeneous real quadratic map satisfying $\ip{\Q(u)}{u} = 0$ for all $u \in \R^4$. For each plane $L = \Span(x, y)$ with orthonormal basis $\{x, y\}$, the trace $\Q(x) + \Q(y)$ is basis-independent; set
\[
  F_\Q(L) := \pr_{L^\perp}\bigl(\Q(x) + \Q(y)\bigr) \in L^\perp.
\]
For $y \in \Sph$ and $u \perp y$, define the polarized quadratic vector
\begin{equation}\label{eq:polar}
  \Pp_y(u, u) := \abs{u}^2 \Q(y) + \Q(u) - y\ip{\Q(u)}{y} - u\ip{\Q(y)}{u},
\end{equation}
extended symmetrically to $\Pp_y(u_1, u_2)$ ($u_1, u_2 \perp y$). Whenever $\{x, y\}$ is an orthonormal basis of $L$, we have $\Pp_y(x, x) = F_\Q(L)$ and $\ip{\Pp_y(u, u)}{u} = 0$.

\begin{prop}[Basic second-variation perturbation]\label{prop:mean_tensor}
For every homogeneous quadratic map $\Q : \R^4 \to \R^4$ with $\ip{\Q(u)}{u} = 0$, there exists an explicit real-analytic symmetric two-tensor $h_\Q$ on $\cM$, natural under orthogonal coordinate changes preserving $\Q$, with $h_\Q|_{T_L} \equiv 0$ for all $L \in \Grass(\R^4)$. For $g_0 + s h_\Q$, the first $s$-variation of sectional curvature vanishes along $\D_{\mathrm I}$, and the reduced second coefficient of the curvature numerator in $(e_1, e_2)$ equals
\begin{equation}\label{eq:reduced_one}
  R(r)\,\abs{F_\Q(L)}^2, \qquad
  \bar R := \frac{1}{\ell}\int_0^\ell R(r)\dd r > 0,
\end{equation}
where $R(r)$ is a universal real-analytic function on $\R$, even about both $r = 0$ and $r = \ell$.
\end{prop}

\subsection{Construction and analytic extension of \texorpdfstring{$h_\Q$}{h\_Q}}

Recall $v = \cos^2 r$, $a = 1 + 4v$, $\tilde a = 5 - 4v$, and $\lambda, \mu$ from~\eqref{eq:warp}. Define on a neighborhood of $v \in [0, 1]$ the real-analytic functions $\Delta, \Lambda, \phi, \psi$ of $v$, together with the real-analytic $r$-profiles $p_1, p_2$:
\begin{equation}\label{eq:profile}
\begin{aligned}
  \Delta &:= 1 - \frac{2\omega\mu}{\lambda} = \frac{a}{5\tilde a}, &
  \Lambda &:= \lambda^2\Delta = c^2 - \mu^2, \\
  \phi(v) &:= \frac{1 - v}{a}, &
  \psi(v) &:= -\frac{2}{5}(1 - v)^4(5 + v)\sqrt{\frac{a}{\tilde a}}, \\
  p_1(r) &:= -\lambda\Delta\psi, &
  p_2(r) &:= \lambda\psi' - \lambda'\psi + 2\mu\phi.
\end{aligned}
\end{equation}
Writing $\alpha_1 \odot \alpha_2 := \frac{1}{2}(\alpha_1 \otimes \alpha_2 + \alpha_2 \otimes \alpha_1)$, define on the regular set $0 < r < \ell$:
\begin{equation}\label{eq:actualh}
  h_\Q := 2p_1(r)\ip{\Pp_y(\diff y, \diff y)}{x} + 2p_2(r)\,\diff r \odot \ip{F_\Q(L)}{\diff x}.
\end{equation}
Since $\diff y(e_1) = -x$, $\diff x(e_1) = y$, $\diff x(e_2) = \diff y(e_2) = 0$, and $\Pp_y(x, x) = F_\Q(L) \perp x$, the tangential restriction $h_\Q|_{T_L}$ vanishes identically on every $T_L$. Differentiating $\ip{\Pp_y(u, u)}{u} \equiv 0$ at $u = x$ along $Zy \in x^\perp$ gives $2\ip{\Pp_y(x, Zy)}{x} = -\ip{F_\Q(L)}{Zy}$, so the mixed entries of $h_\Q$ along $T_L$ are precisely
\begin{equation}\label{eq:mixed}
  h_\Q(e_1, V_Z) = p_1(r)\ip{F_\Q(L)}{Zy}, \qquad
  h_\Q(e_2, V_Z) = p_2(r)\ip{F_\Q(L)}{Zx}.
\end{equation}
To explain the factor $5 + v = 5(1 + v/5)$ in $\psi$: replacing $5 + v$ by $5(1 + \gamma v)$ gives $p_2/\sin r = \frac{2(\gamma - 1/5)}{\sqrt 5} v + O(v^2)$ near $v = 0$, so $\gamma = 1/5$ creates the divisibility by $v^2$ needed below while leaving the radial mean unchanged by Lemma~\ref{lem:shift}.

\begin{lemma}[Analytic extension of $h_\Q$]\label{lem:analytic_h}
The symmetric two-tensor $h_\Q$ in~\eqref{eq:actualh} extends real-analytically across both singular loci $\{p = q\}$ ($r = 0$) and $\{p = -q\}$ ($r = \ell$).
\end{lemma}

\begin{proof}
Using $\partial_r = -2\sin r\cos r\,\partial_v$ and~\eqref{eq:warp}, direct differentiation of~\eqref{eq:profile} yields $p_1 = \cos r\,\tilde p_1(v)/\sqrt{\tilde a}$ and $p_2 = \sin r\,\tilde p_2(v)/\sqrt{\tilde a}$, where
\begin{equation}\label{eq:MN}
  \tilde p_1(v) := \frac{2(1 - v)^4(5 + v)a}{25\tilde a}, \qquad
  \tilde p_2(v) := \frac{2(1 - v)v^2}{a\tilde a}\bigl(32v^4 + 20v^3 - 289v^2 + 384v - 146\bigr).
\end{equation}
Because $a, \tilde a \in [1, 5]$ on $[0, 1]$, both $p_1/(\cos r\sin^8 r)$ and $p_2/(\sin^3 r\cos^4 r)$ extend real-analytically in $v = \abs{\xx}^2$ to a neighborhood of $[0, 1]$. Substituting $x = \xx/\cos r$, $y = \yy/\sin r$, and $\diff y = (\sin^2 r\,\diff\yy - \yy\ip{\yy}{\diff\yy})/\sin^3 r$ into~\eqref{eq:actualh}, each $\diff y$ contributes at most $\sin^3 r$ in the denominator and the two explicit $y$-slots in $\Pp_y$ contribute $\sin^2 r$, so $\sin^8 r\,\Pp_y(\diff y, \diff y)$ is polynomial in $(\yy, \diff\yy)$, while $\cos r$ cancels the denominator of $x$. For the second term, $U_\Q := \sin^2 r\cos^2 r\,F_\Q(L) = \abs{\yy}^2\Q(\xx) + \abs{\xx}^2\Q(\yy) - \xx\ip{\Q(\yy)}{\xx} - \yy\ip{\Q(\xx)}{\yy}$ is polynomial, and $F_\Q(L) \perp x$ together with $\diff r = \ip{\yy}{\diff\yy}/(\sin r\cos r)$ gives
\[
  \diff r \odot \ip{F_\Q(L)}{\diff x} = \frac{\ip{\yy}{\diff\yy} \odot \ip{U_\Q}{\diff\xx}}{\sin^3 r\,\cos^4 r}.
\]
Both denominators are cleared by the analytic factors of $p_1$ and $p_2$, proving global real-analyticity and naturality on $\cM$.
\end{proof}

\subsection{The curvature polynomial on the fixed torus}

Consider $g_0 + s h_\Q$ on the fixed torus $T_L$. Because $h_\Q|_{T_L} \equiv 0$ and $T_L$ is totally geodesic and flat at $s = 0$, the Gauss equation gives $\partial_s \sec_{g_0 + s h_\Q}|_{s=0} = 0$ everywhere along $\D_{\mathrm I}$. Let $S$ denote the linear $s$-derivative of the second fundamental form of $T_L$. Using the commuting coordinate fields $V_Z$ along $T_L$, Koszul's formula gives $\ip{S_{ij}}{V_Z} = \frac{1}{2}(\partial_i h_\Q(e_j, V_Z) + \partial_j h_\Q(e_i, V_Z))$. By~\eqref{eq:mixed} and $x_u = y$, $y_u = -x$, $x_r = y_r = 0$, setting $F := F_\Q(L)$ yields
\begin{equation}\label{eq:shape}
  S_{11} = s_{11} X_F, \qquad S_{12} = s_{12} Y_F, \qquad S_{22} = s_{22} X_F,
\end{equation}
where
\[
  s_{11} := -\frac{p_1}{\lambda}, \qquad
  s_{12} := \frac{p_1' + p_2}{2\mu}, \qquad
  s_{22} := \frac{p_2'}{\lambda}.
\]
Normalize first to a single unit normal component $\abs{F} = 1$ in a fixed unit direction $n \in L^\perp$. On the unperturbed plane $(e_1, e_2)$, Gauss's equation contributes $s_{12}^2 - s_{11} s_{22}$ at order $s^2$. By Codazzi, the linear $s$-derivatives of the curvature entries coupling to tilts are
\[
  \nabla^\perp_1 S_{22} - \nabla^\perp_2 S_{12} = (\omega s_{22} - s_{12}')Y, \qquad
  \nabla^\perp_2 S_{11} - \nabla^\perp_1 S_{12} = (s_{11}' + \omega s_{12})X.
\]
Hence the only tilt variables with nonzero linear terms are $W_1^Y = s\nu_1$ and $W_2^X = s\nu_2$. By~\eqref{eq:tilt}, their positive definite quadratic tilt matrix $\mathsf M$ on $v_* := (\nu_1, \nu_2)^t$ is
\begin{equation}\label{eq:costblock}
  \mathsf M := \begin{pmatrix} \kappa_1 & \kappa_{12} \\ \kappa_{12} & \kappa_2 \end{pmatrix}, \qquad
  \kappa_1 := -\frac{\mu''}{\mu}, \quad
  \kappa_2 := \Delta + \omega^2, \quad
  \kappa_{12} := \frac{-\lambda' + \omega\mu'}{\mu} - 2\frac{\mu' - \omega\lambda'}{\lambda}.
\end{equation}
The remaining orthogonal tilt blocks are positive definite with zero linear terms and minimize at zero. Minimizing the $s^2$-coefficient of the curvature numerator on the fixed torus therefore reduces to minimizing
\begin{equation}\label{eq:poly}
  \F_{\phi,\psi}(v_*) := s_{12}^2 - s_{11}s_{22} + 2(\omega s_{22} - s_{12}')\nu_1 + 2(s_{11}' + \omega s_{12})\nu_2 + v_*^t \mathsf M v_*.
\end{equation}

\subsection{An exact tilt-translation identity}

The structure of $(p_1, p_2)$ in~\eqref{eq:profile} separates the regularity profile $\psi$ from the curvature-gain profile $\phi$ before minimization.

\begin{lemma}[Fixed-torus translation identity]\label{lem:shift}
For arbitrary smooth profiles $\phi, \psi$ on $(0, \ell)$, put $\varphi := \psi/\lambda$ and $u_* := (\mu\varphi,\; \lambda\varphi')^t$. Then
\begin{equation}\label{eq:translation}
  \F_{\phi,\psi}(v_*) = \F_{\phi,0}(v_* + u_*) - \frac{1}{2}(\Delta\psi^2)''.
\end{equation}
\end{lemma}

\begin{proof}
Since $\Lambda = \lambda^2\Delta = c^2 - \mu^2$ and $\Lambda' = -2\mu\mu'$, we have $p_1 = -\Lambda\varphi$ and $p_2 = \lambda^2\varphi' + 2\mu\phi$. Inserting these into~\eqref{eq:shape} and using $2\omega\mu = \lambda(1 - \Delta) = (\lambda^2 - \Lambda)/\lambda$ gives
\[
  s_{11} = \frac{\Lambda}{\lambda}\varphi, \qquad
  s_{12} = \phi + \mu'\varphi + \omega\lambda\varphi', \qquad
  s_{22} = \frac{(\lambda^2\varphi')' + 2(\mu\phi)'}{\lambda}.
\]
When $\psi = 0$, the linear tilt coefficients before doubling are $b_* := (C_1, C_2)^t$, where
\begin{equation}\label{eq:linearcoeff}
  C_1 := \frac{\omega(2\mu\phi)'}{\lambda} - \phi' = -\Delta\phi' + \frac{2\omega\mu'}{\lambda}\phi, \qquad
  C_2 := \omega\phi.
\end{equation}
For general $\psi$, the linear coefficients before doubling equal $b_* + \mathsf M u_*$: indeed, the extra terms in $\omega s_{22} - s_{12}'$ are $-\mu''\varphi + (\omega\lambda' - \omega'\lambda - \mu')\varphi'$, and those in $s_{11}' + \omega s_{12}$ are $((\Lambda/\lambda)' + \omega\mu')\varphi + \kappa_2\lambda\varphi'$. Differentiating $2\lambda\mu\omega = \lambda^2 + \mu^2 - c^2$ gives $\omega'\lambda\mu = \lambda\lambda' + \mu\mu' - \omega\lambda'\mu - \omega\lambda\mu'$, and substituting this directly into both coefficients yields
\begin{align*}
  \omega\lambda' - \omega'\lambda - \mu'
  &= \lambda\left(\frac{-\lambda' + \omega\mu'}{\mu} - 2\frac{\mu' - \omega\lambda'}{\lambda}\right) = \kappa_{12}\lambda, \\
  \lambda\bigl((\Lambda/\lambda)' + \omega\mu'\bigr)
  &= \lambda(\lambda' - 2\omega'\mu - \omega\mu')
   = -\lambda\lambda' + \omega\lambda\mu' - 2\mu\mu' + 2\omega\lambda'\mu = \lambda\mu\kappa_{12},
\end{align*}
where the second line uses $\Lambda/\lambda = \lambda - 2\omega\mu$. For the constant term, all products of $\phi$ or $\phi'$ with $\varphi$ or $\varphi'$ cancel identically against $2b_*^t u_*$ via $\Delta + 2\omega\mu/\lambda = 1$, leaving
\begin{align*}
  s_{12}^2 - s_{11}s_{22} - \phi^2 - 2b_*^t u_* - u_*^t\mathsf M u_*
  &= (\mu'^2 + \mu\mu'')\varphi^2 + 4\mu\mu'\varphi\varphi' - \Lambda\bigl((\varphi')^2 + \varphi\varphi''\bigr) \\
  &= -\frac{1}{2}(\Lambda\varphi^2)''.
\end{align*}
Since $\Lambda\varphi^2 = \Delta\psi^2$, the constant, linear, and quadratic parts of both sides of~\eqref{eq:translation} coincide.
\end{proof}

Because translation leaves the minimum over $v_* \in \R^2$ unchanged, setting $\kappa_* := \kappa_1 - \kappa_{12}^2/\kappa_2 > 0$ and completing the square first in $\nu_2$ (using $\phi^2 - C_2^2/\kappa_2 = \Delta\phi^2/\kappa_2$) and then in $\nu_1$ yields
\begin{equation}\label{eq:R_def}
  Q_\phi := \frac{\Delta}{\kappa_2}\phi^2 - \frac{\bigl(C_1 - \kappa_{12} C_2/\kappa_2\bigr)^2}{\kappa_*}, \qquad
  R(r) := \min_{v_*} \F_{\phi,\psi}(v_*) = Q_\phi(r) - \frac{1}{2}(\Delta\psi^2)''.
\end{equation}
Notice that $\Delta\psi^2$ is a rational function of $v = \cos^2 r$ regular on $[0, 1]$, so its $r$-derivative vanishes at $r = 0$ and $r = \ell$; hence $\int_0^\ell R(r)\dd r = \int_0^\ell Q_\phi(r)\dd r$.

\subsection{Exact evaluation of the positive mean}

Putting $B_0 := 5 + 184v - 64v^2 > 0$ on $[0, 1]$ and differentiating~\eqref{eq:warp} gives $\lambda' = -\sin r/a^{3/2}$, $\mu' = \cos r/\tilde a^{3/2}$, and hence
\[
  \kappa_2 = \frac{B_0}{25a\tilde a}, \qquad
  \kappa_{12} = -\frac{5 + 32v}{5\sqrt{a}\,\tilde a^{3/2}}, \qquad
  \kappa_* = \frac{128v(1 + v)}{\tilde a B_0} > 0 \quad (v \in (0, 1]).
\]
With $\phi(v) = (1 - v)/a$, direct substitution produces
\[
  C_1 - \frac{\kappa_{12} C_2}{\kappa_2} = \frac{\sin r\cos r\,(1370 - 3284v + 1664v^2)}{5\tilde a^2 B_0}.
\]
Expanding~\eqref{eq:R_def} over a common denominator, the factors $v$ and $B_0$ cancel identically between numerator and denominator, reducing $Q_\phi$ to the rational partial-fraction decomposition
\begin{equation}\label{eq:fraction}
  Q_\phi(r) = -\frac{5}{64} - \frac{79}{9600\tilde a} + \frac{9}{800\tilde a^2} + \frac{3}{640\tilde a^3} + \frac{169}{1200(1 + v)}
\end{equation}
(a direct polynomial identity in $v$ upon clearing the denominator $9600\tilde a^3(1+v)$). For $c_1 > \abs{c_2}$, substituting $s_0 = \tan r$ evaluates $\frac{1}{\ell}\int_0^\ell (c_1 + c_2\cos 2r)^{-1}\dd r = (c_1^2 - c_2^2)^{-1/2}$. Applying this to $\tilde a = 3 - 2\cos 2r$ (differentiating once and twice in $c_1$ at $c_1 = 3, c_2 = -2$) gives the means of $\tilde a^{-1}, \tilde a^{-2}, \tilde a^{-3}$ as $1/\sqrt{5},\; 3/5^{3/2},\; 11/5^{5/2}$, while $(1 + v)^{-1} = 2/(3 + \cos 2r)$ has mean $1/\sqrt{2}$. Therefore
\begin{equation}\label{eq:mean}
  \bar R = \frac{1}{\ell}\int_0^\ell Q_\phi(r)\dd r
  = -\frac{5}{64} + \frac{7\sqrt{5}}{60000} + \frac{169\sqrt{2}}{2400} > 0,
\end{equation}
since even the last summand satisfies $(169\sqrt{2}/2400)^2 = 57122/5760000 > (5/64)^2 = 35156.25/5760000$ (numerically $\bar R \approx 0.02172$). By~\eqref{eq:fraction}, $Q_\phi$ and $R$ extend real-analytically in $v = \cos^2 r$ across both endpoints $r = 0, \ell$. Summing over two orthogonal normal directions in $L^\perp$ multiplies the minimum by $\abs{F_\Q(L)}^2$, and continuity of the reduced coefficient from Lemma~\ref{lem:reduction} extends~\eqref{eq:reduced_one} across $\{p = \pm q\}$, proving Proposition~\ref{prop:mean_tensor}.

\section{Equivariant Quadratic Maps and Their Common Zeros}
\label{sec:maps}

Under $A(z, w) = (\zeta z, \zeta^2 w)$, the coordinates $(z, w)$ carry weights $(1, 2)$ modulo $5$ while $(\bar z, \bar w)$ carry weights $(-1, -2)$. Pairing quadratic monomials of weights $1$ and $2$ modulo $5$ whose radial components cancel produces two homogeneous quadratic maps $\Q_1, \Q_2 : \C^2 \to \C^2$:
\begin{equation}\label{eq:maps}
  \Q_1(z, w) := (\bar z w,\; -z^2), \qquad
  \Q_2(z, w) := (-\bar w^2,\; \bar z\bar w), \qquad
  \Q_\pm := \Q_1 \pm \Q_2.
\end{equation}
Each $\Q_i$ satisfies $\Rea\ip{\Q_i(z, w)}{(z, w)}_\C = 0$ and commutes with both $A$ and complex conjugation $(z, w) \mapsto (\bar z, \bar w)$. Abbreviate $F_i := F_{\Q_i}(L)$ and $F_\pm := F_1 \pm F_2$, and set
\[
  \rho(L)^2 := \abs{F_+}^2 + \abs{F_-}^2 = 2\bigl(\abs{F_1}^2 + \abs{F_2}^2\bigr).
\]
Using the background isometry $\iota(p, q) := (p, -q)$, define
\begin{equation}\label{eq:h_total}
  h := h_{\Q_+} + \iota^* h_{\Q_-}.
\end{equation}
In regular coordinates~\eqref{eq:reg_coords}, $\iota$ exchanges $x$ and $y$, sends $r$ to $\ell - r$, reverses both $e_1$ and $e_2$, and swaps the orthogonal normal subbundles $\mathcal X := X_{L^\perp}$ and $\mathcal Y := Y_{L^\perp}$. By~\eqref{eq:shape}, the linear second fundamental form components and active tilt pairs of the two summands lie in strictly complementary blocks:
\[
  \begin{array}{c|ccc|c}
    & S_{11} & S_{12} & S_{22} & \text{active tilts} \\ \hline
    h_{\Q_+} & \mathcal X & \mathcal Y & \mathcal X & (W_1^Y, W_2^X) \\
    \iota^* h_{\Q_-} & \mathcal Y & \mathcal X & \mathcal Y & (W_1^X, W_2^Y)
  \end{array}
\]
Even though $F_+$ and $F_-$ need not be orthogonal, $\mathcal X \perp \mathcal Y$ kills all cross terms in the Gauss equation, while Codazzi couples the two rows to complementary tilt pairs with no cross term in~\eqref{eq:tilt}. Thus the two minima add directly, giving the reduced curvature numerator for $g_0 + s h$ in $(e_1, e_2)$:
\begin{equation}\label{eq:both_terms}
  R(r)\abs{F_+}^2 + R(\ell - r)\abs{F_-}^2.
\end{equation}

\begin{prop}[Exact zero set and degeneracy orders of $\rho$]\label{prop:zeros}
The zeros of $\rho$ in $\Grass(\R^4)$ are precisely the seven planes $P_z, P_w, L_0, \dots, L_4$ in~\eqref{eq:seven}. At each $L_k$, the map $L \mapsto (F_1(L), F_2(L))$ has invertible differential (rank $4$). Defining on oriented orthonormal frames $\{x, y\}$ the complex invariants
\begin{equation}\label{eq:xi_eta}
  \xi(x, y) := \bar z_x w_y - \bar z_y w_x, \qquad
  \eta(x, y) := z_x w_y - z_y w_x,
\end{equation}
where $x = (z_x, w_x)$ and $y = (z_y, w_y)$, we have the two-sided asymptotic bounds
\begin{equation}\label{eq:orders}
  \rho(L)^2 \asymp \abs{\eta}^2 + \abs{\xi}^4 \quad \text{near } P_z, \qquad
  \rho(L)^2 \asymp \abs{\xi}^2 + \abs{\eta}^4 \quad \text{near } P_w.
\end{equation}
\end{prop}

\begin{proof}
Reversing the orientation of $\{x, y\}$ negates both $\xi$ and $\eta$. Given $L \in \Grass(\R^4)$, diagonalize the Hermitian pullback to $L$ of $(z, w) \mapsto z$, choosing an orthonormal basis $\{x, y\}$ of $L$ whose $z$-projections (and hence also $w$-projections) are real-orthogonal in $\C$. Adjusting signs and common coordinate phases, write
\[
  x = \bigl(e^{i\varphi_1}\cos\gamma_1,\; e^{i\varphi_2}\sin\gamma_1\bigr), \qquad
  y = \bigl(ie^{i\varphi_1}\cos\gamma_2,\; ie^{i\varphi_2}\sin\gamma_2\bigr),
\]
for angles $\varphi_1, \varphi_2, \gamma_1, \gamma_2 \in \R$ (valid also when a projection is rank-deficient, as a zero component imposes no phase constraint). Then
\[
  n_1 := \bigl(-e^{i\varphi_1}\sin\gamma_1,\; e^{i\varphi_2}\cos\gamma_1\bigr), \qquad
  n_2 := \bigl(-ie^{i\varphi_1}\sin\gamma_2,\; ie^{i\varphi_2}\cos\gamma_2\bigr)
\]
form an orthonormal basis of $L^\perp$. Setting
\[
  S_+ := \sin(\gamma_1 + \gamma_2), \quad S_- := \sin(\gamma_1 - \gamma_2), \qquad
  \chi_1 := \varphi_2 - 2\varphi_1, \quad \chi_2 := -\varphi_1 - 2\varphi_2,
\]
direct substitution gives $\xi = i S_+ e^{i(\varphi_2 - \varphi_1)}$, $\eta = -i S_- e^{i(\varphi_2 + \varphi_1)}$, and
\begin{align*}
  \Q_1(x) + \Q_1(y) &= \bigl(e^{i(\varphi_2 - \varphi_1)} S_+ \cos(\gamma_1 - \gamma_2),\; e^{2i\varphi_1} S_+ S_-\bigr), \\
  \Q_2(x) + \Q_2(y) &= \bigl(-e^{-2i\varphi_2} S_+ S_-,\; e^{-i(\varphi_1 + \varphi_2)} S_- \cos(\gamma_1 + \gamma_2)\bigr).
\end{align*}
Projecting orthogonally onto $n_1, n_2$ via angle-addition identities yields the exact components
\begin{equation}\label{eq:components}
  F_1 = -S_+\bigl(\sin\gamma_2\cos\chi_1,\; \sin\gamma_1\sin\chi_1\bigr), \qquad
  F_2 = S_-\bigl(\cos\gamma_2\cos\chi_2,\; \cos\gamma_1\sin\chi_2\bigr).
\end{equation}

We classify all zeros of $(F_1, F_2)$ according to the vanishing of $S_+$ and $S_-$.
\begin{itemize}
  \item \emph{Case 1: $S_+ = S_- = 0$.} Then $\gamma_1 \pm \gamma_2 \in \pi\Z$, so either $\sin\gamma_1 = \sin\gamma_2 = 0$ ($L = P_z$) or $\cos\gamma_1 = \cos\gamma_2 = 0$ ($L = P_w$).
  \item \emph{Case 2: Exactly one of $S_+, S_-$ vanishes.} If $S_- = 0$ and $S_+ \neq 0$, then $\gamma_1 - \gamma_2 \in \pi\Z$ gives $\sin^2\gamma_1 = \sin^2\gamma_2$; they cannot vanish lest $S_+ = 0$, so~\eqref{eq:components} forces $F_1 \neq 0$. Symmetrically, $S_+ = 0$ and $S_- \neq 0$ forces $F_2 \neq 0$.
  \item \emph{Case 3: $S_+ S_- \neq 0$.} By~\eqref{eq:components}, $F_1 = 0$ requires at least one of $\sin\gamma_1, \sin\gamma_2$ to vanish (since $\cos\chi_1$ and $\sin\chi_1$ cannot both vanish), and $F_2 = 0$ requires at least one of $\cos\gamma_1, \cos\gamma_2$ to vanish, necessarily at different indices. Reordering $\{x, y\}$ sets $\gamma_1 = 0, \gamma_2 = \pi/2$. Writing $\vartheta_1 := \varphi_1$ and $\vartheta_2 := \varphi_2 + \pi/2$ (so $L = \Span\{(e^{i\vartheta_1}, 0), (0, e^{i\vartheta_2})\}$), the remaining conditions $\cos\chi_1 = \sin\chi_2 = 0$ read
  \[
    \vartheta_2 - 2\vartheta_1 \equiv 0 \pmod{\pi}, \qquad
    \vartheta_1 + 2\vartheta_2 \equiv 0 \pmod{\pi},
  \]
  which yield $5\vartheta_1 \equiv 0 \pmod{\pi}$ and $\vartheta_2 \equiv 2\vartheta_1 \pmod{\pi}$, precisely the five real planes $L_0, \dots, L_4$ in~\eqref{eq:seven}.
\end{itemize}

\smallskip\noindent\emph{Non-degeneracy at $L_0, \dots, L_4$.} At $L_0 = \R \times \R$, parametrize nearby planes to first order by $x = (1 + i t_1, i t_2)$ and $y = (i t_3, 1 + i t_4)$ ($t_1, \dots, t_4 \in \R$), with $L^\perp$ spanned to first order by $n_1 = (i - t_1, -t_3)$ and $n_2 = (-t_2, i - t_4)$. Direct substitution gives
\[
  \Q_1(x) + \Q_1(y) = \bigl(i(t_2 - t_3),\; -1 - 2i t_1\bigr) + O(\abs{t}^2), \qquad
  \Q_2(x) + \Q_2(y) = \bigl(-1 + 2i t_4,\; -i(t_2 + t_3)\bigr) + O(\abs{t}^2).
\]
Taking real inner products with $n_1$ and $n_2$ (keeping the normal projections of the $O(1)$ tangential values $(0, -1)$ and $(-1, 0)$) yields the first-order components $(t_2,\; t_4 - 2t_1)$ for $F_1$ and $(t_1 + 2t_4,\; -t_3)$ for $F_2$. Since the Jacobian determinant is $\det\begin{psmallmatrix}-2 & 1 \\ 1 & 2\end{psmallmatrix} = -5 \neq 0$, the differential has rank $4$ at $L_0$, and hence at every $L_k$ by $A$-equivariance.

\smallskip\noindent\emph{Local coordinates and degeneracy order at $P_z, P_w$.} Near $P_z$, write $L$ as a graph $w = c_1 z + c_2\bar z$ ($c_1, c_2 \in \C$) with $x = (1, c_1+c_2)/\sqrt{1+\abs{c_1+c_2}^2}$ and $y = (i, i(c_1-c_2))/\sqrt{1+\abs{c_1-c_2}^2}$. Since $x$ and $y$ are unit and orthogonal to first order, Gram--Schmidt modifies $y$ only at $O(\abs{c_1}^2 + \abs{c_2}^2)$, so $(\xi, \eta)$ has differential $(2i c_1, -2i c_2)$ at $(0, 0)$. Hence $(\xi, \eta)$ are smooth local real coordinates for $\Grass(\R^4)$ at $P_z$; swapping $(z, w)$ maps $(\xi, \eta) \mapsto (-\bar\xi, -\eta)$, so they also give local coordinates at $P_w$.

Near $P_z$, both $\cos\gamma_1$ and $\cos\gamma_2$ stay close to $1$, so~\eqref{eq:components} gives $\abs{F_2} \asymp \abs{S_-} = \abs{\eta}$ and $\abs{F_1} \le C\abs{S_+}(\abs{S_+} + \abs{S_-})$. If $\abs{S_-} \le \frac{1}{2}\abs{S_+}$, adding and subtracting $\sin(\gamma_1 \pm \gamma_2)$ bounds $\min(\abs{\sin\gamma_1}, \abs{\sin\gamma_2})$ below by a positive multiple of $\abs{S_+}$, giving $\abs{F_1} \asymp \abs{S_+}^2 = \abs{\xi}^2$; if instead $\abs{S_-} > \frac{1}{2}\abs{S_+}$, then $\abs{F_2}^2 \asymp \abs{S_-}^2$ already dominates $\abs{S_+}^4$. In both regimes $\rho^2 \asymp \abs{\eta}^2 + \abs{\xi}^4$ near $P_z$, and the symmetric argument gives $\rho^2 \asymp \abs{\xi}^2 + \abs{\eta}^4$ near $P_w$.
\end{proof}

\section{Curvature Redistribution and Analytic Gluing}
\label{sec:redistribution}

To convert the radial oscillation~\eqref{eq:both_terms} into the uniform pointwise coefficient $\bar R\,\rho(L)^2$, we add the $s^2 k$ correction in~\eqref{eq:ansatz}. Because $h|_{T_L} \equiv 0$ and $T_L$ is flat and totally geodesic at $s = 0$, adding $s^2 k$ shifts the reduced numerator of Lemma~\ref{lem:reduction} along $\D_{\mathrm I}$ solely by the first variation of intrinsic curvature on $c^2\diff u^2 + \diff r^2$:
\begin{equation}\label{eq:linear}
  \mathcal L(k|_{T_L}) := \partial_u\partial_r k_{12} - \frac{1}{2}\partial_r^2 k_{11} - \frac{1}{2}\partial_u^2 k_{22}.
\end{equation}

\subsection{Endpoint compatibility and the quadratic trace identity}

Define $b_1(r) := \bar R - R(r)$ and set
\begin{equation}\label{eq:b_pm}
\begin{aligned}
  m_1 &:= \int_0^\ell (\ell - u)\,b_1(u)\dd u, \\
  b_+(r) &:= -2\int_0^r (r - u)\,b_1(u)\dd u, \qquad
  b_-(r) := -2\int_0^r (r - u)\,b_1(\ell - u)\dd u, \\
  \beta(r, L) &:= b_+(r)\abs{F_+}^2 + b_-(r)\abs{F_-}^2.
\end{aligned}
\end{equation}
Because $b_1$ is real-analytic, even about both $0$ and $\ell$, and has zero mean on $[0, \ell]$, both $b_\pm$ extend real-analytically in $v = \cos^2 r$ around $[0, 1]$ with $b_\pm(0) = b_\pm'(0) = b_\pm'(\ell) = 0$. Moreover, $b_+(\ell) = -2m_1$ and $b_-(\ell) = +2m_1$, so
\begin{equation}\label{eq:beta_end}
  \beta(0, L) = 0, \qquad
  \beta(\ell, L) = -2m_1\bigl(\abs{F_+}^2 - \abs{F_-}^2\bigr) = -8m_1\ip{F_1}{F_2}.
\end{equation}
By construction, $-\frac{1}{2}\partial_r^2\beta(r, L) = b_1(r)\abs{F_+}^2 + b_1(\ell - r)\abs{F_-}^2$. To extend $k$ across $\{p = -q\}$ ($r = \ell$), where $x$ drops out of $(p, q)$, we split the boundary mismatch $-8m_1\ip{F_1}{F_2}$ symmetrically between $x$ and $y$.

\begin{lemma}[Quadratic trace identity]\label{lem:trace_id}
Using~\eqref{eq:xi_eta}, define for $x \in \Sph$ and $y \in T_x\Sph$ the quadratic form
\begin{equation}\label{eq:K_form}
  K_x(y, y) := -\Rea\bigl(\xi(x, y)\eta(x, y)\,w_x\bar z_x + \xi(x, y)\overline{\eta(x, y)}\,\bar w_x\bar z_x\bigr).
\end{equation}
Then $K_x(y, y)$ is invariant under $A$ and complex conjugation. On any orthonormal frame $(x, y)$ of $L$, writing $K_x := K_x(y, y)$ and $K_y := K_y(x, x)$, we have
\begin{equation}\label{eq:match}
  K_x + K_y = 2\ip{F_1}{F_2}.
\end{equation}
\end{lemma}

\begin{proof}
Under $A$, $\xi$ has weight $1$ and $\eta$ has weight $3$, so $\xi\eta w_x\bar z_x$ and $\xi\bar\eta\bar w_x\bar z_x$ have weights $5 \equiv 0$ and $-5 \equiv 0 \pmod{5}$; taking real parts preserves conjugation invariance. Under any orthonormal change of basis $(x', y') = (x, y)O$ ($O \in \mathrm O(2)$), alternating real bilinearity gives $\xi(x', y') = (\det O)\,\xi(x, y)$ and $\eta(x', y') = (\det O)\,\eta(x, y)$, so both $\xi\eta$ and $\xi\bar\eta$ are $\mathrm O(2)$-invariant. In particular, swapping $x$ and $y$ preserves $\xi\eta$ and $\xi\bar\eta$, yielding
\[
  K_x + K_y = -\Rea\Bigl[\xi(x, y)\eta(x, y)\bigl(w_x\bar z_x + w_y\bar z_y\bigr) + \xi(x, y)\overline{\eta(x, y)}\bigl(\bar w_x\bar z_x + \bar w_y\bar z_y\bigr)\Bigr],
\]
where the traces $w_x\bar z_x + w_y\bar z_y$ and $\bar w_x\bar z_x + \bar w_y\bar z_y$ are also $\mathrm O(2)$-invariant. Thus $K_x + K_y$ is independent of the choice of orthonormal basis of $L$. In the adapted frame of~\eqref{eq:components}, where $\xi\eta = S_+ S_- e^{2i\varphi_2}$, $\xi\bar\eta = -S_+ S_- e^{-2i\varphi_1}$, $w_x\bar z_x + w_y\bar z_y = e^{i(\varphi_2 - \varphi_1)} S_+ \cos(\gamma_1 - \gamma_2)$, and $\bar w_x\bar z_x + \bar w_y\bar z_y = e^{-i(\varphi_1 + \varphi_2)} S_- \cos(\gamma_1 + \gamma_2)$, we obtain
\begin{align*}
  K_x + K_y
  &= -\Rea\Bigl[S_+^2 S_- e^{i(3\varphi_2 - \varphi_1)}\cos(\gamma_1 - \gamma_2) - S_+ S_-^2 e^{-i(3\varphi_1 + \varphi_2)}\cos(\gamma_1 + \gamma_2)\Bigr] \\
  &= -S_+^2 S_-\cos(\gamma_1 - \gamma_2)\cos(\chi_1 - \chi_2) + S_+ S_-^2\cos(\gamma_1 + \gamma_2)\cos(\chi_1 + \chi_2),
\end{align*}
using $\chi_1 - \chi_2 = 3\varphi_2 - \varphi_1$ and $\chi_1 + \chi_2 = -3\varphi_1 - \varphi_2$. Meanwhile~\eqref{eq:components} gives
\begin{align*}
  2\ip{F_1}{F_2}
  &= -2S_+ S_-\bigl(\sin\gamma_2\cos\gamma_2\cos\chi_1\cos\chi_2 + \sin\gamma_1\cos\gamma_1\sin\chi_1\sin\chi_2\bigr) \\
  &= -\frac{1}{2}S_+ S_-\Bigl[(\sin 2\gamma_1 + \sin 2\gamma_2)\cos(\chi_1 - \chi_2) + (\sin 2\gamma_2 - \sin 2\gamma_1)\cos(\chi_1 + \chi_2)\Bigr] \\
  &= -S_+^2 S_-\cos(\gamma_1 - \gamma_2)\cos(\chi_1 - \chi_2) + S_+ S_-^2\cos(\gamma_1 + \gamma_2)\cos(\chi_1 + \chi_2),
\end{align*}
proving~\eqref{eq:match}.
\end{proof}

By~\eqref{eq:beta_end} and~\eqref{eq:match}, $\beta(\ell, L) = -4m_1(K_x + K_y)$. We prescribe the leaf restriction of $k$ by
\begin{equation}\label{eq:boundary}
  k_{11} = 4m_1 K_x + \beta(r, L) = -4m_1 K_y + \beta(r, L) - \beta(\ell, L), \qquad
  k_{12} = k_{22} = 0.
\end{equation}
Because $K_x$ is independent of $r$, $-\frac{1}{2}\partial_r^2 k_{11} = -\frac{1}{2}\partial_r^2 \beta(r, L)$ cancels the oscillation in~\eqref{eq:both_terms}.

\subsection{Global analytic extension}

Write $\Pp_x^\pm, \Pp_y^\pm$ for the polarizations~\eqref{eq:polar} with $\Q = \Q_\pm$, and for a vector-valued one-form $\alpha$ set $\abs{\alpha}^2(X, Y) := \ip{\alpha(X)}{\alpha(Y)}$. Define on the regular subset of $\cM$:
\begin{equation}\label{eq:collark}
\begin{aligned}
  k^x &:= 4m_1 K_x(\diff x, \diff x) + \sum_{\pm} \frac{b_\pm(r)}{\sin^2 r}\abs{\Pp_x^\pm(\yy, \diff x)}^2, \\
  k^y &:= -4m_1 K_y(\diff y, \diff y) + \sum_{\pm} \frac{b_\pm(r) - b_\pm(\ell)}{\cos^2 r}\abs{\Pp_y^\pm(\xx, \diff y)}^2.
\end{aligned}
\end{equation}
Since $\diff x(e_1) = y$, $\diff y(e_1) = -x$, $\diff x(e_2) = \diff y(e_2) = 0$, and $\Pp_x^\pm(y, y) = \Pp_y^\pm(x, x) = F_\pm$, both $k^x$ and $k^y$ restrict on every regular cylinder of $T_L$ to~\eqref{eq:boundary}.

\begin{prop}[Global analytic correction tensor]\label{prop:analytic_k}
The weighted blend
\begin{equation}\label{eq:actualk}
  k := \frac{\cos^{10} r\,k^x + \sin^{10} r\,k^y}{\cos^{10} r + \sin^{10} r}
\end{equation}
extends to a globally defined, real-analytic symmetric two-tensor on $\cM$, invariant under $(A, A)$ and complex conjugation. For $g_0 + s h + s^2 k$, the reduced second coefficient of sectional curvature along $\D_{\mathrm I}$ equals
\begin{equation}\label{eq:target}
  c^{-2}\bar R\,\rho(L)^2 = 5\bar R\,\rho(L)^2.
\end{equation}
\end{prop}

\begin{proof}
Because $b_\pm$ are real-analytic in $v = \cos^2 r$ on a neighborhood of $[0, 1]$ with $b_\pm(0) = 0$, both $b_\pm(r)/\sin^2 r = b_\pm/(1 - v)$ and $(b_\pm(r) - b_\pm(\ell))/\cos^2 r = (b_\pm - b_\pm(\ell))/v$ are real-analytic in $v$. Inserting $x = \xx/\cos r$ and $\diff x = (\cos^2 r\,\diff\xx - \xx\ip{\xx}{\diff\xx})/\cos^3 r$, the quartic-in-$x$, bilinear-in-$\diff x$ form $K_x(\diff x, \diff x)$ and the squared forms $\abs{\Pp_x^\pm(\yy, \diff x)}^2$ each acquire at most $\cos^{10} r$ in the denominator, with all leftover powers of $\cos r$ even; hence $\cos^{10} r\,k^x$ is globally real-analytic on $\cM$. By symmetry, $\sin^{10} r\,k^y$ is globally real-analytic on $\cM$, and the denominator $\cos^{10} r + \sin^{10} r = v^5 + (1 - v)^5 \ge 1/16$ never vanishes.

Invariance follows from~\eqref{eq:maps} and Lemma~\ref{lem:trace_id}. Since $k^x$ and $k^y$ share the exact same leaf restriction~\eqref{eq:boundary}, so does $k$, independently of the $r$-dependent blending weights. Combining~\eqref{eq:both_terms} and~\eqref{eq:linear} gives reduced numerator $\bar R\rho(L)^2$, and dividing by $c^2 = 1/5$ yields~\eqref{eq:target} on the regular locus, extending across $\{p = \pm q\}$ by continuity of the reduced coefficient in a fixed smooth tube around $\D_{\mathrm I}$.
\end{proof}

\section{Uniform Control and Proof of Theorem~\ref{thm:main}}
\label{sec:uniform}

Assemble the full two-parameter family $g_{\delta,s} := g_0 + \delta H + s h + s^2 k$. Fix a small smooth tubular neighborhood $\mathcal U \subset \mathcal G$ of $\D_{\mathrm I}$ over all of $\cM$, including $\{p = \pm q\}$ (where fibers are allowed to move the base point in $\cM$). By Lemma~\ref{lem:reduction} and compactness, on a small parameter rectangle around $(0,0)$ each fiber over $\tau \in \D_{\mathrm I}$ has a unique smooth minimizer with minimum curvature $m(\delta, s, \tau)$. Since $m(\delta, 0, \tau) \equiv 0$ and $\partial_s m|_{s=0} \equiv 0$ (as $h|_{T_L} \equiv 0$ and $\II_\delta|_{T_L} \equiv 0$), Taylor's formula with integral remainder gives
\begin{equation}\label{eq:Phi}
  m(\delta, s, \tau) = s^2\,\Phi(\delta, s, \tau), \qquad
  \Phi(0, 0, \tau) = 5\bar R\,\rho(L)^2,
\end{equation}
where $\Phi$ is jointly smooth in $(\delta, s, \tau)$ and $L \in \Grass(\R^4)$ is the unique plane associated to $\tau \in \D_{\mathrm I}$.

The main analytic task of this section is to show that the error $\Phi(\delta, s, \tau) - \Phi(0, 0, \tau)$ stays $o(1)\,\rho(L)^2$ uniformly on $\D_{\mathrm I}$, so that higher-order perturbations cannot create new negative-curvature directions near the seven zero tori. We handle the two degeneracy types by different mechanisms:
\begin{enumerate}
  \item Near the five real tori $T_{L_k}$, where $\rho(L)^2$ vanishes quadratically, the involutive isometries $(\sigma_k, \sigma_k)$ kill all first derivatives of $\Phi$ along $\mathcal G_{L_k}$, so ordinary second-order Taylor expansion suffices.
  \item Near the two coordinate tori $T_{P_z}$ and $T_{P_w}$, where $\rho(L)^2$ vanishes with mixed weights $\abs{\eta}^2 + \abs{\xi}^4$ (resp.\ $\abs{\xi}^2 + \abs{\eta}^4$), we first establish $m(\delta, s, \tau) = O(\rho^2)$ on regular charts via Koszul, Gauss, and Codazzi estimates; the converse of the weighted Taylor lemma (Lemma~\ref{lem:weight}) forces all weighted derivatives of order $< 4$ to vanish at regular torus angles, smoothness extends this vanishing by density across the singular circles $\{p = \pm q\}$, and the forward direction of Lemma~\ref{lem:weight} upgrades it to the uniform $o(1)\,\rho(L)^2$ bound.
\end{enumerate}

\subsection{A weighted Taylor lemma}

To control the quartic degeneracy~\eqref{eq:orders} near $P_z$ (and symmetrically $P_w$), assign weight $1$ to the two real components of $\xi$ and weight $2$ to the two real components of $\eta$.

\begin{lemma}[Weighted fourth-order Taylor estimate]\label{lem:weight}
Let $F(\xi, \eta)$ be a $C^4$ function of two real vector variables on a product of balls about $(0,0)$. If $\partial_\xi^\alpha \partial_\eta^\beta F(0, 0) = 0$ whenever $\abs{\alpha} + 2\abs{\beta} < 4$, then on any smaller compact product of balls,
\[
  \abs{F(\xi, \eta)} \le C\norm{F}_{C^4}\bigl(\abs{\xi}^4 + \abs{\eta}^2\bigr).
\]
Conversely, if $F(\xi, \eta) = O(\abs{\xi}^4 + \abs{\eta}^2)$ near $(0, 0)$, then all indicated partial derivatives vanish at $(0, 0)$.
\end{lemma}

\begin{proof}
For $(\xi, \eta) \neq (0, 0)$, put $s_1 := (\abs{\xi}^4 + \abs{\eta}^2)^{1/4}$, $E_0 := \xi/s_1$, and $J_0 := \eta/s_1^2$, so $\abs{E_0}, \abs{J_0} \le 1$. Along $t \mapsto F(t E_0, t^2 J_0)$, the derivatives of orders $0, 1, 2, 3$ at $t = 0$ vanish by hypothesis, while the fourth derivative on $[0, s_1]$ is bounded by $C\norm{F}_{C^4}$ by the chain rule; Taylor's formula at $t = s_1$ yields $\abs{F(\xi, \eta)} \le C\norm{F}_{C^4} s_1^4 = C\norm{F}_{C^4}(\abs{\xi}^4 + \abs{\eta}^2)$. Conversely, expanding $t \mapsto F(t E_0, t^2 J_0) = O(t^4)$ forces the polynomial coefficients of $t^0, t^1, t^2, t^3$ in $(E_0, J_0)$ to vanish identically, so every partial derivative with $\abs{\alpha} + 2\abs{\beta} < 4$ vanishes at $(0, 0)$.
\end{proof}

\subsection{Uniform relative bound}

\begin{prop}[Uniform relative bound]\label{prop:uniform}
Uniformly for $\tau \in \D_{\mathrm I}$, we have
\begin{equation}\label{eq:weighted}
  \abs{\Phi(\delta, s, \tau) - \Phi(0, 0, \tau)} \le o(1)\,\rho(L)^2
  \qquad \text{as } (\delta, s) \longrightarrow (0, 0).
\end{equation}
Moreover, on each of the seven tori $T_{P_z}, T_{P_w}, T_{L_0}, \dots, T_{L_4}$, the tangent planes are the unique strict fiber minimizers with $m(\delta, s, \tau) = 0$.
\end{prop}

\begin{proof}
Write $\II^{\delta,s}$ and $\nabla^{\delta,s}$ for the second fundamental form and connection of $g_{\delta,s}$.

\smallskip\noindent\textbf{Step 1: The five real tori $T_{L_k}$.}
Let $\sigma_k(z, w) := (\zeta^{2k}\bar z, \zeta^{4k}\bar w)$ be $A^{2k}$ composed with complex conjugation. Its fixed set in $\C^2$ is $L_k$, and it acts as $-I_2$ on $L_k^\perp$. Every term of $g_{\delta,s}$ is invariant under the simultaneous involution $(\sigma_k, \sigma_k)$ (including $H$, since complex conjugation on $\C^2$ has real determinant $+1$), so $T_{L_k}$ is totally geodesic in $g_{\delta,s}$. Since $\rho(L_k) = 0$,~\eqref{eq:boundary} restricts $g_{\delta,s}$ on $T_{L_k}$ to $\diff r^2 + (c^2 + 4m_1 s^2 K_x(y, y))\diff u^2$, which depends only on $u$ and is therefore flat first on the regular cylinders and hence on all of $T_{L_k}$.

Furthermore, $(\sigma_k, \sigma_k)$ fixes $T_{L_k}$ pointwise (where $\sec_{g_{\delta,s}}|_{\mathcal G_{L_k}} \equiv 0$) and acts as $-I$ on both $T^\perp T_{L_k}$ and the pure tilt space along the regular part of $T_{L_k}$. Because $TT_{L_k}$, $T^\perp T_{L_k}$, and pure tilts span $T\mathcal G$ along the regular part of $\mathcal G_{L_k}$, the full differential $\diff(\sec_{g_{\delta,s}})$ vanishes there and hence everywhere on $\mathcal G_{L_k}$ by continuity. Every $\tau \in \mathcal G_{L_k}$ is thus critical in any smooth fiber slice, and strict fiber convexity makes it the unique minimizer with $m(\delta, s, \tau) = 0$. Consequently $\Phi(\delta, s, \cdot)$ and its first derivatives vanish identically along $\mathcal G_{L_k}$. Since $\rho(L)$ is comparable to Euclidean distance from $L_k$ in $\Grass(\R^4)$ by Proposition~\ref{prop:zeros}, Taylor's theorem with second-order remainder proves~\eqref{eq:weighted} on a neighborhood of the five $\mathcal G_{L_k}$.

\smallskip\noindent\textbf{Step 2: Coordinate tori on regular charts.}
Fix $P_z$, and let $d_L$ denote smooth coordinate distance from $L$ to $P_z$ in $\Grass(\R^4)$. On a relatively compact open regular chart $\{r \in (r_0, \ell - r_0)\}$, fix smooth coordinates $L = (L^1, \dots, L^4)$ near $P_z$ and a smooth initial frame $(x_0(L), y_0(L))$ on $L$, using $(u, r)$ along each leaf $T_L$. Derivatives in $(u, r)$ of any fixed order preserve the $d_L$- and $\rho$-orders below.

By~\eqref{eq:orders}, $d_L^2 = O(\rho)$. On the unperturbed leaf $T_L$,~\eqref{eq:boundary} gives $\diff r^2 + G\,\diff u^2$ with $G := c^2 + s^2(4m_1 K_x + \beta(r, L))$. Since $\beta$ is a smooth $r$-combination of $\abs{F_\pm}^2$, we have $\beta, \beta_r, \beta_{rr} = O(\rho^2)$ with first $L$-derivatives $O(\rho)$. By~\eqref{eq:K_form}, at $P_z$ both $\xi, \eta$ vanish and $w_x = 0$, so $K_x = O(d_L^3)$ with first $L$-derivatives $O(d_L^2) = O(\rho)$. Because $K_x$ is independent of $r$, the intrinsic curvature numerator $-\sqrt{G}\,\partial_r^2\sqrt{G} = -\frac{1}{2}G_{rr} + \frac{G_r^2}{4G}$ is $O(\rho^2)$ with first $L$-derivatives $O(\rho)$.

Relative to the $g_0$-splitting $TT_L \oplus T^\perp T_L$, all mixed entries of $g_{\delta,s}$ and their $(u, r)$-derivatives are $O(\rho)$: $H$ has zero mixed entries along $T_L$ since three arguments lie in the two-plane $L$; $h$ has mixed entries $O(\abs{F_\pm}) = O(\rho)$ by~\eqref{eq:mixed}; in~\eqref{eq:collark}, mixed evaluations of $\abs{\Pp_x^\pm(\yy, \diff x)}^2$ or $\abs{\Pp_y^\pm(\xx, \diff y)}^2$ contain a factor $F_\pm = O(\rho)$, while polarizing $K_x(\diff x, \diff x)$ (or $K_y(\diff y, \diff y)$) in one velocity slot gives $O(d_L^2) = O(\rho)$ because each term retains one factor of $\xi(x, y)$ or $\eta(x, y)$ (which is $O(d_L)$) multiplied by $w_x\bar z_x$ or $w_y\bar z_y$ (also $O(d_L)$, since $w_x = w_y = 0$ on $P_z$, and symmetrically $z_x = z_y = 0$ on $P_w$). The blending weights in~\eqref{eq:actualk} depend only on $r$.

For each coordinate field $\partial_{L^\alpha}$ in $(L, u, r)$, $g_0(\partial_{L^\alpha}, e_1)$ is independent of $(u, r)$ (as $(x(u), y(u))$ rotates rigidly in $L$) and $g_0(\partial_{L^\alpha}, e_2) = 0$. Hence the $g_0$-normal fields $N_\alpha := \partial_{L^\alpha} - c^{-2}g_0(\partial_{L^\alpha}, e_1)e_1$ commute with $e_1, e_2$ and span $T^\perp T_L$ with locally bounded inverse on the chart. Writing $\widehat\Gamma^h_{ij}$ for the induced Christoffel symbols of $g_{\delta,s}|_{T_L}$, Koszul's formula (with all Lie brackets vanishing) reads
\[
  2g_{\delta,s}\bigl(\II^{\delta,s}(e_i, e_j), N_\alpha\bigr)
  = \partial_i g_{\delta,s}(e_j, N_\alpha) + \partial_j g_{\delta,s}(e_i, N_\alpha) - N_\alpha\bigl(g_{\delta,s}(e_i, e_j)\bigr) - 2\sum_{h=1}^2 \widehat\Gamma^h_{ij}\,g_{\delta,s}(e_h, N_\alpha).
\]
Every term on the right (including both $\partial_{L^\alpha} G$ and $\partial_u G$) and its $(u, r)$-derivatives are $O(\rho)$, so $\abs{\II^{\delta,s}} + \abs{\nabla^{\perp,\delta,s}\II^{\delta,s}} = O(\rho)$ along the leaf.

By Gauss's equation on $T_L$, $\sec_{g_{\delta,s}}(e_1 \wedge e_2) = O(\rho^2)$, and differentiating $\abs{\II^{\delta,s}}^2$ (using bounded first derivatives of $\II^{\delta,s}$) gives $O(\rho)$ for all derivatives along $\D_{\mathrm I}$. By Codazzi's equation
\[
  \ip{R^{\delta,s}(e_i, e_j)e_k}{N}_{g_{\delta,s}}
  = \ip{(\nabla^{\perp,\delta,s}_{e_i}\II^{\delta,s})(e_j, e_k) - (\nabla^{\perp,\delta,s}_{e_j}\II^{\delta,s})(e_i, e_k)}{N}_{g_{\delta,s}}
\]
for every $g_{\delta,s}$-normal vector $N \in (TT_L)^{\perp_{g_{\delta,s}}}$, together with $\mathcal K_{g_{\delta,s}}(e_1, e_2) = O(\rho^2)$, all pure tilt derivatives of $\sec_{g_{\delta,s}}$ at $(e_1, e_2)$ are $O(\rho)$. Since $T\D_{\mathrm I}$ and pure tilts span $T\mathcal G$ at regular points, the fiber gradient of $\sec_{g_{\delta,s}}$ at the Gauss image $\tau$ of $T_L$ is $O(\rho)$. On any fiber disk where the curvature function $f_*$ satisfies $\nabla^2 f_* \ge \kappa I$ ($\kappa > 0$), minimizing the quadratic lower bound around the origin yields
\[
  f_*(0) - \frac{\abs{\nabla f_*(0)}^2}{2\kappa} \le \min f_* \le f_*(0),
\]
giving $m(\delta, s, \tau) = O(\rho^2)$ on the regular chart, and along $T_{P_z}$ itself $m(\delta, s, \tau) = 0$ with the tangent plane as unique strict minimum (extending to $\{p = \pm q\}$ by continuity of $m$ and of the smooth fiber minimizer of Lemma~\ref{lem:reduction}). The identical argument holds near $P_w$.

\smallskip\noindent\textbf{Step 3: Weighted extension across the singular loci.}
Near $\mathcal G_{P_z}$, $\D_{\mathrm I}$ is smoothly a torus bundle over $\Grass(\R^4)$ with angle coordinates $(\theta_1, \theta_2)$ covering the singular circles $\theta_1 - \theta_2 \in \{0, \pi\}$. Using the local coordinates $(\xi, \eta)$ near $P_z$ from Proposition~\ref{prop:zeros}, for fixed small $(\delta, s)$ with $s \neq 0$ and every regular pair $(\theta_1, \theta_2)$, Step~2 and~\eqref{eq:orders} give
\[
  \Phi(\delta, s, \xi, \eta, \theta_1, \theta_2) = O_{\delta, s, \theta_1, \theta_2}\bigl(\abs{\xi}^4 + \abs{\eta}^2\bigr).
\]
By the converse in Lemma~\ref{lem:weight}, every partial derivative of $\Phi(\delta, s, \cdot)$ in $(\xi, \eta)$ with $\abs{\alpha} + 2\abs{\beta} < 4$ vanishes identically at all regular $(\theta_1, \theta_2)$. By smoothness of $\Phi$ on $\D_{\mathrm I}$, these coefficient vanishings extend by density to $\theta_1 - \theta_2 \in \{0, \pi\}$ and by continuity to $s = 0$.

Now apply the forward implication of Lemma~\ref{lem:weight} to $E_{\delta,s} := \Phi(\delta, s, \cdot) - \Phi(0, 0, \cdot)$, which converges to $0$ in $C^4(\D_{\mathrm I})$ as $(\delta, s) \to (0, 0)$. On a compact chart covering $\mathcal G_{P_z}$ (including $\{p = \pm q\}$),~\eqref{eq:orders} gives
\[
  \abs{\Phi(\delta, s, \tau) - \Phi(0, 0, \tau)} \le C\norm{E_{\delta,s}}_{C^4}\bigl(\abs{\xi}^4 + \abs{\eta}^2\bigr) \le o(1)\,\rho(L)^2
\]
uniformly in $(\theta_1, \theta_2)$, and symmetrically near $\mathcal G_{P_w}$ with $\xi$ and $\eta$ interchanged. On the compact complement of fixed neighborhoods of the seven marked Gauss images $\mathcal G_{P_z}, \mathcal G_{P_w}, \mathcal G_{L_0}, \dots, \mathcal G_{L_4}$, $\rho(L)^2$ is bounded away from zero while $E_{\delta,s} \to 0$ uniformly, completing the proof of~\eqref{eq:weighted}.
\end{proof}

\subsection{Completion of the proof of Theorem~\ref{thm:main}}

\begin{proof}[Proof of Theorem~\ref{thm:main}]
Form $g_{\delta,s} = g_0 + \delta H + s h + s^2 k$ from~\eqref{eq:background},~\eqref{eq:H_def},~\eqref{eq:actualh},~\eqref{eq:h_total}, and~\eqref{eq:actualk}. By~\eqref{eq:mean},~\eqref{eq:Phi}, and Proposition~\ref{prop:uniform}, there exist $\delta_0, s_0 > 0$ such that $g_{\delta,s}$ is a Riemannian metric on $\cM$ whenever $\abs{\delta} \le \delta_0$, $\abs{s} \le s_0$, and throughout the fixed tubular neighborhood $\mathcal U \subset \mathcal G$ of $\D_{\mathrm I}$,
\begin{equation}\label{eq:lower_bound}
  m(\delta, s, \tau) \ge \frac{5\bar R}{2}\,s^2 \rho(L)^2 \qquad (\tau \in \D_{\mathrm I}).
\end{equation}
Shrinking $\delta_0$ via Proposition~\ref{prop:onlyone}, fix $\delta \in (-\delta_0, \delta_0) \setminus \{0\}$ so that $\sec_{g_\delta} > 0$ on the compact complement $\mathcal G \setminus \mathcal U$. Then choose $s \in (-s_0, s_0) \setminus \{0\}$ small enough that $\sec_{g_{\delta,s}} > 0$ persists on $\mathcal G \setminus \mathcal U$. Inside $\mathcal U$,~\eqref{eq:lower_bound} and strict fiber convexity imply that sectional curvature is strictly positive except on the fibers over the seven tori where $\rho(L) = 0$; on those fibers, Proposition~\ref{prop:uniform} identifies the tangent planes of the seven tori as the unique strict minimizers with curvature zero. Each $T_{L_k}$ is flat and totally geodesic by Proposition~\ref{prop:uniform}; on $T_{P_z}$ and $T_{P_w}$, the regular-chart estimates and vanishing of $K_x, \beta$ extend flatness and $\II^{\delta,s} \equiv 0$ globally across $\{p = \pm q\}$ by continuity.

Since every term in $g_{\delta,s}$ is real-analytic and $\Gamma$-invariant and $\pi_\Gamma : \cM \to M$ has local real-analytic inverses, $g_{\delta,s}$ descends to a real-analytic metric $g$ on $M$ with $\sec_g \ge 0$. The $\Gamma$-invariant tori $T_{P_z}$ and $T_{P_w}$ project by $5:1$ coverings onto disjoint embedded totally geodesic flat tori $\bar T_z, \bar T_w \subset M$, while the five disjoint tori $T_{L_k}$ are permuted transitively by $\Gamma$ and map diffeomorphically onto a third embedded totally geodesic flat torus $\bar T_\R \subset M$. At each of the four intersection points of $T_{L_0}$ with $T_{P_z}$ (and likewise with $T_{P_w}$), the isometry $(\sigma_0, \sigma_0)$ acts as $+I$ on $TT_{L_0}$ and as $-I$ on $TT_{P_z}$ (resp.\ $TT_{P_w}$), so $\bar T_\R$ meets each of $\bar T_z$ and $\bar T_w$ cleanly and $g$-orthogonally in four points. Because $\pi_\Gamma$ is a local isometry, the zero planes of $g$ are precisely the tangent planes of $\bar T_z \cup \bar T_w \cup \bar T_\R$, giving $Z(g) = \bar T_z \cup \bar T_w \cup \bar T_\R$, $\dim_{\mathrm H} Z(g) = 2$, and $\HH^2(Z(g)) = \operatorname{Area}(\bar T_z) + \operatorname{Area}(\bar T_w) + \operatorname{Area}(\bar T_\R) \in (0, \infty)$. Together with Section~\ref{sec:lower}, this completes Theorem~\ref{thm:main}.
\end{proof}

\section{Minimizing Closed Geodesics}
\label{sec:geodesics}

We conclude by identifying all minimizing closed geodesics responsible for Synge's topological obstruction in Section~\ref{sec:lower}. Identify $\pi_1(M)$ with $\Z/5\Z$ via the generator $(A, A)$.

\begin{prop}[Minimizing closed geodesics]\label{prop:shortest}
For the metric $g$ of Theorem~\ref{thm:main}, the minimum length in every nontrivial free homotopy class $m \in \{\pm 1, \pm 2\} \subset \Z/5\Z$ is $\frac{2\pi}{5\sqrt{5}}$. The minimizing closed geodesics in classes $\pm 1$ lie in $\bar T_z$, and those in classes $\pm 2$ lie in $\bar T_w$. In each case, they are precisely the projections of simultaneous equal-speed rotations through angle $\pm 2\pi/5$ in the corresponding pair of coordinate circles.
\end{prop}

\begin{proof}
Let $\gamma$ be a length-minimizing closed geodesic in a nontrivial class $m \in \{\pm 1, \pm 2\}$. By~\eqref{eq:index} and $\sec_g \ge 0$, the periodic parallel unit normal field $V$ along $\gamma$ satisfies $\sec_g(V \wedge \dot\gamma) = 0$ everywhere. At any single point $\gamma(0)$, the zero plane $\Span(\dot\gamma(0), V(0))$ must coincide with the tangent plane of one of the three tori $\bar T_z, \bar T_w, \bar T_\R$ (even at an intersection point, where only two zero planes exist). Because all three tori are totally geodesic, uniqueness of geodesics with given initial data keeps $\gamma$ inside that single torus for all time. Every closed loop in $\bar T_\R$ lifts to a closed loop in $T_{L_0} \subset \cM$ and is therefore null-homotopic in $M$, leaving only $\bar T_z$ and $\bar T_w$.

Since $H, h, k$ all restrict to zero on $T_{P_z}$ and $T_{P_w}$, the induced metric on either coordinate torus upstairs equals $g_0|_{T_L} = c^2\diff u^2 + \diff r^2$. In circle angles $(\theta_1, \theta_2)$ with $u = \frac{\varepsilon}{2}(\theta_1 + \theta_2)$ and $r = \frac{\varepsilon}{2}(\theta_1 - \theta_2)$ ($\varepsilon = \pm 1$), since $\varepsilon^2 = 1$ this reads
\[
  \frac{c^2}{4}(\diff\theta_1 + \diff\theta_2)^2 + \frac{1}{4}(\diff\theta_1 - \diff\theta_2)^2, \qquad c = \frac{1}{\sqrt{5}}.
\]
Write $j = 1$ on $T_{P_z}$ and $j = 2$ on $T_{P_w}$. A closed geodesic in class $m$ lying in the corresponding quotient torus lifts to a straight segment with angular increments $\Delta\theta_1 = 2\pi(n_1 + jm/5)$ and $\Delta\theta_2 = 2\pi(n_2 + jm/5)$ ($n_1, n_2 \in \Z$), whose squared length equals
\[
  \pi^2\Bigl[c^2\bigl(n_1 + n_2 + 2jm/5\bigr)^2 + (n_1 - n_2)^2\Bigr].
\]
If $n_1 \neq n_2$, the length is at least $\pi$. If $n_1 = n_2$, minimizing over $n_1 \in \Z$ gives length $2\pi c\,\dist(jm/5, \Z)$. For each $m \in \{\pm 1, \pm 2\}$, precisely one of $j = 1, 2$ satisfies $jm \equiv \pm 1 \pmod{5}$ ($j = 1$ for $m = \pm 1$, and $j = 2$ for $m = \pm 2$), achieving the strict minimum length $2\pi c/5 = \frac{2\pi}{5\sqrt{5}} < \pi$ precisely along the equal-speed rotations with $\Delta\theta_1 = \Delta\theta_2 = \pm 2\pi/5$.
\end{proof}

% ...

\end{document}